\documentclass[11pt,a4paper]{article}
\usepackage[margin=2.6cm]{geometry}
\usepackage{amsmath,amssymb,amsthm,amsfonts}
\usepackage{mathtools}
\allowdisplaybreaks
\usepackage{graphicx}
\usepackage[colorlinks=true,linkcolor=blue,citecolor=blue]{hyperref}
\usepackage{enumitem}
\usepackage[authoryear,round]{natbib}
\usepackage{tikz}
\usepackage{orcidlink}
\usetikzlibrary{arrows.meta,positioning,decorations.pathreplacing}
\newtheorem{theorem}{Theorem}[section]
\newtheorem{proposition}[theorem]{Proposition}
\newtheorem{lemma}[theorem]{Lemma}
\theoremstyle{definition}
\newtheorem{definition}[theorem]{Definition}
\theoremstyle{remark}
\newtheorem{remark}[theorem]{Remark}
\newcommand{\ARXIV}[1]{\href{https://arxiv.org/abs/#1}{arXiv:#1}.}
\newenvironment{acks}{\section*{Acknowledgements}}{}
\newcommand{\E}{\mathbf E}
\newcommand{\Pp}{\mathbf P}
\newcommand{\NN}{\mathbb N}
\newcommand{\Nz}{\mathbb N_0}
\newcommand{\RR}{\mathbb R}
\newcounter{pstep}
\newcommand{\step}{\par\smallskip\noindent\stepcounter{pstep}\textup{(\roman{pstep})}\enspace}
\newcommand{\firststep}{\setcounter{pstep}{0}\step}
\newcommand{\pstep}[1]{\par\smallskip\noindent\emph{#1.}\enspace}
\usepackage[font=small]{caption}
\newcommand{\conv}[2]{\xrightarrow[]{#1}_{#2}}
\title{\bf The rate of Muller's ratchet: existence and stationary distribution}
\author{Carola Sophia Heinzel$^{a, \orcidlink{0009-0000-9042-949X} }$  \\
\small$^{a}$   Department of Mathematical Stochastics, University of Freiburg, Freiburg, Germany \\
       \tt{carola.heinzel@stochastik.uni-freiburg.de} \\
}

 \date{\today}
\begin{document}
\maketitle
\begin{abstract}
\noindent
Muller's ratchet is the irreversible accumulation of deleterious mutations in an
asexual population. The class of individuals carrying the fewest mutations can
be lost, and once lost it cannot be recovered. Each such loss is called a
click of the ratchet. A long-standing question is whether the ratchet clicks
at a well-defined asymptotic rate. We establish the existence of this rate for
the Fleming--Viot diffusion limit with selection coefficient $\alpha$,
mutation rate $\lambda$ and population-size parameter $N$. In this model the
state of the population at time $t$ is the vector $X(t)=(X_k(t))_{k\ge0}$,
where $X_k(t)$ is the proportion of individuals that carry exactly $k$
mutations, and $K^\ast(t)$ is the smallest number of mutations carried by an
individual alive at time $t$. The clicks are the jump times of $K^\ast$, so
$K^\ast(t)/t$ measures how fast the ratchet turns. We prove that, for every
initial state with all exponential moments finite, $K^\ast(t)/t$ converges
almost surely and in $L^p$ to $\gamma$ as $t\to\infty$,
where the rate $\gamma\in(0,\lambda)$ is deterministic and independent of the
initial state. We also show that the population seen from the fittest class
has a unique stationary distribution $\pi$, to which its law converges
exponentially fast in total variation, and that
$\gamma=\lambda-\alpha\int\kappa_2\,d\pi$, where $\kappa_2$ is the variance
of the number of mutations in the population.
The proof considers the state of the population at the click times, seen from
the fittest class. This gives a Markov chain. We show that it is positive
Harris recurrent and transfer this to continuous time by a Markov renewal
argument. For this we use previous results by Audiffren and Pardoux and by
Mariani, Pardoux and Velleret, and classical Markov chain theory from Meyn
and Tweedie.
\medskip

\noindent\textbf{Keywords.} Muller's ratchet ; Fleming--Viot process ; Wright--Fisher diffusion ; Harris recurrence ; Markov renewal process ; stationary distribution ; exponential ergodicity
\end{abstract}

\section{Introduction}
\label{sec:intro}

In an asexual population without recombination, a lineage that has acquired a
deleterious mutation cannot shed it, and the class of individuals carrying the
fewest mutations can be lost by chance but never recovered. The smallest number of
mutations in the population therefore increases in irreversible steps. This is Muller's ratchet
\citep{Muller1964,Haigh1978}. In the diffusion limit of a population of size
$N$ with mutation rate $\lambda$ and a selective disadvantage $\alpha$ per
mutation, the frequencies $X_k(t)$ of the class carrying $k$ mutations solve the
Fleming--Viot system
\begin{align}\label{eq:DS}
    d X_k = \Bigl( \alpha \Bigl(\sum_{j\ge0} (j-k)X_j\Bigr) X_k
    + \lambda(X_{k-1} - X_k)\Bigr)dt
    + \sum_{\ell \neq k}\sqrt{\tfrac 1N X_k X_\ell}\, dW_{k\ell},
    \qquad k\in\Nz,
\end{align}
where $X_{-1}:=0$ and $(W_{k\ell})_{k>\ell}$ are independent standard Brownian
motions with $W_{\ell k}:=-W_{k\ell}$. Writing
$K^\ast(t):=\min\{k:X_k(t)>0\}$ for the label of the fittest surviving class,
the clicks of the ratchet are the jumps of $K^\ast$. Whether the ratchet clicks at a well-defined asymptotic rate is the question addressed here. The answer requires an ergodicity statement for an infinite-dimensional, degenerate diffusion whose state space has no compactness to offer.

Well-posedness of \eqref{eq:DS} is due to
\citet{PfaffelhuberStaabWakolbinger2012,AudiffrenPardoux2013}. The
latter also prove that the ratchet clicks in finite time and that the first click time $\tau_1$ has a
finite exponential moment for each initial condition. Heuristics and
asymptotics for the clicking rate are surveyed in
\citet{EtheridgePfaffelhuberWakolbinger2009} and some quantitative results on the rate of the ratchet for large $N$ can be found in \citet{heinzel2026small}. The behaviour of the system
between two clicks is studied by \citet{MarianiPardouxVelleret2025}, who
prove existence and uniqueness of a quasi-stationary distribution, with
exponential convergence to it, for three processes derived from Muller's
ratchet. The present paper is
concerned with the complementary question of the stationary behaviour across
clicks.
\subsection{Main result}
We define
\[
  \mathbb S^\circ:=\Bigl\{x\in[0,1]^{\Nz}:\ \sum_{k\ge0}x_k=1,\
  \sum_{k\ge0}x_ke^{\xi k}<\infty\ \text{for every }\xi\in\RR\Bigr\}
\]
and we write $\Pp_x$ for the law of the solution $X=(X(t))_{t\ge0}$ of
\eqref{eq:DS} with $X(0)=x\in\mathbb S^\circ$. For $x\in\mathbb S^\circ$ define
$\kappa_1(x):=\sum_{k\ge0}k\,x_k$.
The click
times are the jump times of $K^\ast$,
\[
  \tau_0:=0,\qquad
  \tau_n:=\inf\bigl\{t>\tau_{n-1}:\ K^\ast(t)>K^\ast(\tau_{n-1})\bigr\}
  \quad(n\ge1).
\]

\begin{theorem}[Existence of the rate]\label{i:thm:main}
Let $\alpha,\lambda,N>0$. There is a deterministic number
$\gamma\in(0,\lambda)$ such that, for every $x\in\mathbb S^\circ$,
\[
  \frac{K^\ast(t)}{t}\ \conv{t\to\infty}{\Pp_x\text{-a.s.}}\ \gamma .
\]
\end{theorem}
The number $\gamma$ is the rate of the ratchet in the following sense. At each
click $K^\ast$ increases by the number of classes that are lost, so $K^\ast(t)$
is the total number of classes lost up to time $t$, and the limit says
that $\gamma$ classes are lost per unit of time. The proof is assembled in
Section~\ref{sec:conclude}. It considers the type frequencies seen from the
fittest class and their values at the click times,
\begin{equation}\label{eq:Ydef}
  Y(t):=\bigl(X_{K^\ast(t)+k}(t)\bigr)_{k\ge0},\qquad t\ge0 ,
\end{equation}
so that $Y_0(t)$ is the frequency of the fittest class at time $t$.

Our second result describes the process $Y$ for large times. For
$x\in\mathbb S^\circ$ we define
$\kappa_2(x):=\sum_{k\ge0}(k-\kappa_1(x))^2x_k$, the variance of the
number of mutations.
\begin{theorem}[Stationary distribution]\label{i:thm:stat}
Let $\alpha,\lambda,N>0$ and let $\gamma$ be as in Theorem~\ref{i:thm:main}.
There are a probability measure $\pi$ on
$\{y\in\mathbb S^\circ:y_0>0\}$ and constants $\rho>0$ and $c_\pi<\infty$
with the following properties.
\begin{enumerate}[label=\textup{(\alph*)},ref=\thetheorem\textup{(\alph*)},leftmargin=*,itemsep=2pt]
\item\label{i:stat:a} $\int\pi(dy)\,\Pp_y(Y(t)\in B)=\pi(B)$ for every $t\ge0$ and every
  Borel set $B$, and $\pi$ is the only probability measure on
  $\{y\in\mathbb S^\circ:y_0>0\}$ with this property.
\item\label{i:stat:b} For every $x\in\mathbb S^\circ$ and every bounded measurable $f$,
  $\frac1t\int_0^tf(Y(s))\,ds\ \conv{t\to\infty}{\Pp_x\text{-a.s.}}\ \int f\,d\pi$.
\item\label{i:stat:c} For every $x\in\mathbb S^\circ$, every $t\ge0$ and every Borel set $B$,
  $\bigl|\Pp_x(Y(t)\in B)-\pi(B)\bigr|\le c_\pi\,e^{\alpha N\kappa_1(x)}\,e^{-\rho t}$.
\item\label{i:stat:d} $0<\int\kappa_2\,d\pi<\infty$ and
  $\gamma=\lambda-\alpha\int\kappa_2\,d\pi$.
\item\label{i:stat:e} For every $x\in\mathbb S^\circ$ and every $p\in[1,\infty)$,
  $K^\ast(t)/t$ converges to $\gamma$ in $L^p(\Pp_x)$ as $t\to\infty$.
\end{enumerate}
\end{theorem}
By \textup{(a)} the measure $\pi$ is the unique stationary distribution of
the population seen from the fittest class. Part \textup{(d)} says
that the ratchet turns at the mutation rate reduced by $\alpha$ times the
mean variance of the number of mutations under $\pi$.

\subsection{Method}
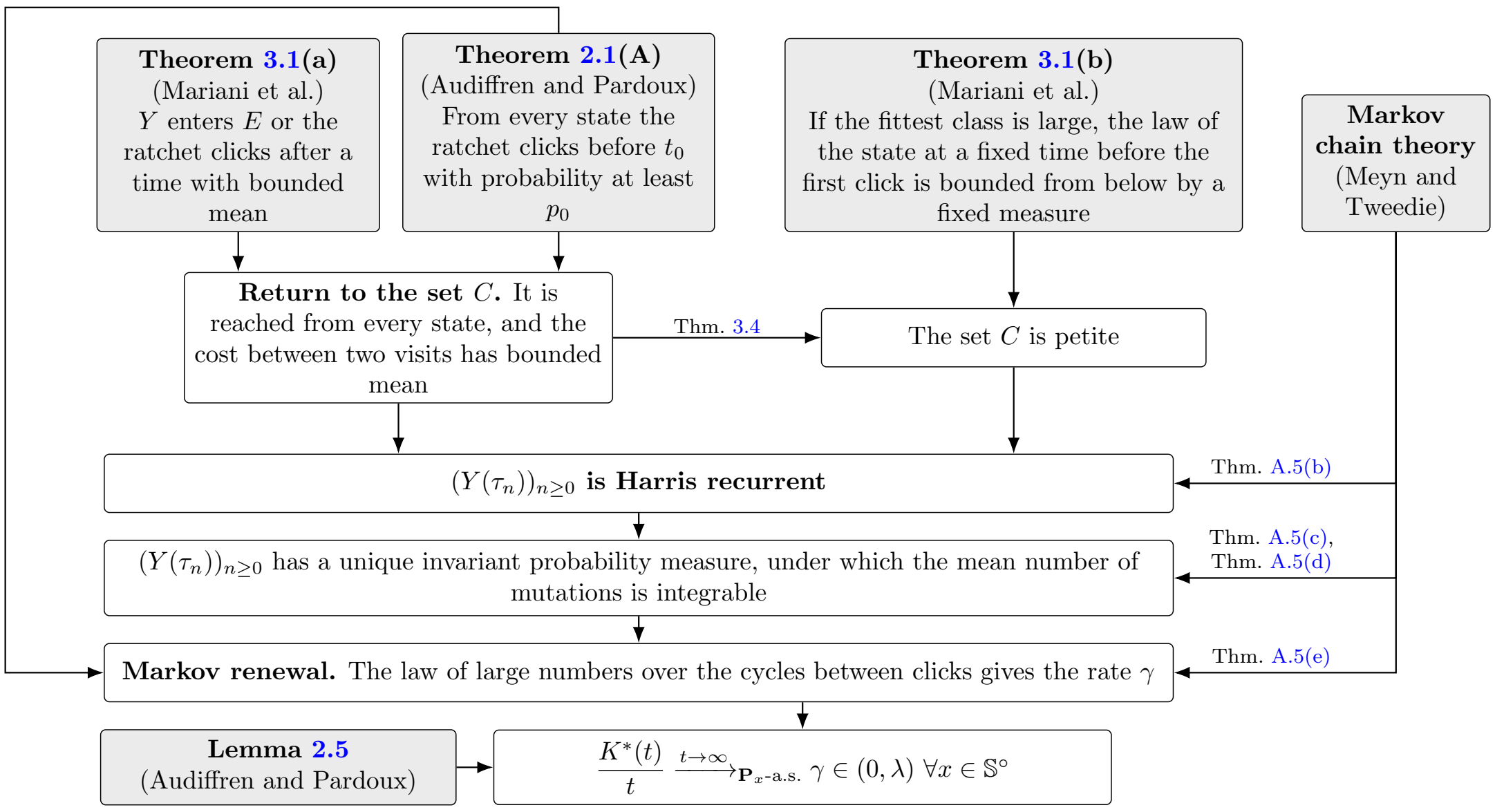
\begin{figure}[h!]
\centering
\resizebox{.9\textwidth}{!}{%
\begin{tikzpicture}[
  font=\small,
  box/.style 2 args={draw,rounded corners=2pt,align=flush center,inner sep=4pt,
              text width=#1,minimum height=#2},
  ar/.style={-{Latex[length=2.2mm]},line width=.6pt},
  lab/.style={font=\scriptsize,inner sep=1.5pt}
]
\tikzset{
  cls/.style={box={#1}{8mm},fill=black!8},
  pln/.style={box={#1}{8mm}}
}
\node[cls=3.6cm,anchor=south] (iw) at (0.1,0.35)
  {\textbf{Theorem~\ref{thm:MPV}(a)}\\ (Mariani et al.)\\
   $Y$ enters $E$ or the ratchet clicks after a time with bounded mean};
\node[cls=4.0cm,anchor=south] (uc) at (4.5,0.35)
  {\textbf{Theorem~\ref{thm:three}(A)}\\ (Audiffren and Pardoux)\\
   From every state the ratchet clicks before $t_0$ with probability at
   least $p_0$};
\node[cls=6.0cm,anchor=south] (mix) at (10.75,0.35)
  {\textbf{Theorem~\ref{thm:MPV}(b)}\\ (Mariani et al.)\\
   If the fittest class is large, the law of the state at a fixed time
   before the first click is bounded from below by a fixed measure};
\node[cls=2.3cm,anchor=south] (mt) at (16.0,0.35)
  {\textbf{Markov chain theory}\\ (Meyn and Tweedie)};
\node[pln=5.6cm] (ret) at (2.3,-1.1)
  {\textbf{Return to the set $C$.}
   It is reached from every state, and the cost between two visits has
   bounded mean};
\node[pln=5.0cm] (min) at (10.75,-1.1)
  {The set $C$ is petite};
\node[pln=14.4cm] (harris) at (5.6,-3.1)
  {\textbf{$(Y(\tau_n))_{n\ge0}$ is Harris recurrent}};
\node[pln=14.4cm] (pos) at (5.6,-4.4)
  {$(Y(\tau_n))_{n\ge0}$ has a unique invariant probability measure, under which
   the mean number of mutations is integrable};
\node[pln=14.4cm] (ren) at (5.6,-5.7)
  {\textbf{Markov renewal.} The law of large numbers over the cycles between
   clicks gives the rate $\gamma$};
\node[cls=4.6cm] (ds) at (0.65,-7)
  {\textbf{Lemma~\ref{lem:runmax}}\\ (Audiffren and Pardoux)};
\node[pln=8.2cm] (fin) at (7.85,-7)
  {$\dfrac{K^\ast(t)}{t}\conv{t\to\infty}{\Pp_x\text{-a.s.}}\gamma\in(0,\lambda)$ $\forall x\in\mathbb S^\circ$};
\draw[ar] (iw.south) -- (iw.south|-ret.north);
\draw[ar] (uc.south) -- (uc.south|-ret.north);
\draw[ar] (mix.south) -- (mix.south|-min.north);
\draw[ar] (ret.east) -- node[lab,above]{Thm.~\ref{thm:descent}} (min.west);
\draw[ar] (ret.south) -- (ret.south|-harris.north);
\draw[ar] (min.south) -- (min.south|-harris.north);
\draw[ar] (harris.south) -- (pos.north);
\draw[ar] (pos.south) -- (ren.north);
\draw[ar] (uc.north) -- ++(0,.35) -| (-3.1,-5.7) -- (ren.west);
\draw[ar] (fin.north|-ren.south) -- (fin.north);
\draw[ar] (ds.east) -- (fin.west);
\draw[ar] (mt.south) |- node[lab,above,pos=.78]{Thm.~\ref{mt:prop:harris}} (harris.east);
\draw[ar] (mt.south) |- node[lab,above,pos=.78,align=center]{Thm.~\ref{mt:thm:inv},\\ Thm.~\ref{mt:prop:pos}} (pos.east);
\draw[ar] (mt.south) |- node[lab,above,pos=.78]{Thm.~\ref{mt:thm:lln}} (ren.east);
\end{tikzpicture}}
\caption{The structure of the proof of Theorem~\ref{i:thm:main}. Grey: quoted
from the literature. White: proved in this paper. The set $C$ consists of
the states in which the mean number of mutations is bounded by a constant.
The cost is the number of clicks plus the sum of the mean numbers of
mutations at these clicks.}
\label{fig:strategy}
\end{figure}

The proof of Theorem~\ref{i:thm:main} is a Markov renewal argument
(Section~\ref{sec:proofmain}). Its structure is shown in
Figure~\ref{fig:strategy}. The click times cut the path of $Y$ into cycles. If $(Y(\tau_n))_{n\ge0}$ is positive Harris recurrent, the law of large numbers for Markov chains shows
that $K^\ast(t)/t$ converges to $\gamma$, the mean number of classes lost at
a click divided by the mean length of a cycle (Section~\ref{sec:conclude}).

The following is new. First, we prove that $(Y(\tau_n))_{n\ge0}$ returns to a
set $C$ of states with a bounded mean number of mutations, and that the
mean cost of a return is bounded (Section~\ref{sec:return}). For this we
bound the number of clicks by means of $\kappa_1(Y)$, which every click
lowers by at least $1$ and which grows on average by less than $1$ between
two clicks (Theorem~\ref{thm:descent}). Second, we deduce from this return
and from a result of \citet{MarianiPardouxVelleret2025} (Theorem~\ref{thm:MPV}) that $C$ is petite
(Section~\ref{sec:minorisation}). The two properties of $C$
(Theorem~\ref{thm:three}) give the positive Harris recurrence of
$(Y(\tau_n))_{n\ge0}$ and, by the renewal argument,
Theorem~\ref{i:thm:main}.

Third, we prove Theorem~\ref{i:thm:stat}
(Section~\ref{sec:erg}). The law of large numbers applied to the integral
of $f(Y)$ over a cycle gives parts \textup{(b)} and \textup{(a)}, the
equation for $\kappa_1(X)$ gives part \textup{(d)}, and the geometric
ergodic theorem for Markov chains, applied to $Y$ at the multiples of a
fixed time, gives part \textup{(c)}. Known results and auxiliary proofs are
collected in Appendix~\ref{app:known}.

\subsection{Notation}
Throughout, $\alpha,\lambda,N>0$ are fixed. Write
$\mathbb S:=\bigl\{x\in[0,1]^{\Nz}:\ \sum_{k\ge0}x_k=1\bigr\}$ for the set of
probability measures on $\Nz$. It is a Polish space with the topology of
weak convergence, which for elements of $\mathbb S$ is the convergence of
all coordinates. The set
$\mathcal S:=\{y\in\mathbb S^\circ:\ y_0>0\}$
is the state space of the process $Y$ and of $(Y(\tau_n))_{n\ge0}$. The shift
$\mathfrak s$ is defined by $(\mathfrak s x)_k:=x_{k-1}$, with $x_{-1}:=0$. If
$X$ solves \eqref{eq:DS}, then so does $\mathfrak s X$, with the driving
Brownian motions re-indexed.

$\E_x$ is the expectation under $\Pp_x$. We write
$\Pp$ and $\E$ when the initial state is arbitrary. The filtration
$(\mathcal F_t)_{t\ge0}$ is generated by $X$, and $\mathcal F_\varrho$ is the
$\sigma$-field of the events up to a stopping time $\varrho$. The click
times and the entrance times that occur in this paper are stopping times of
this filtration (Lemma~\ref{lem:stop}). We write $\mathfrak c$ for a finite positive constant that depends only on
$(\alpha,\lambda,N)$ and whose value may change from line to line. We write $a\wedge b$ for the minimum of $a$ and $b$,
$a^+:=\max\{a,0\}$, and $\#A$ for the number of elements of
a set $A$.

\section{Proof of Theorem~\ref{i:thm:main}}\label{sec:conclude}
Theorem~\ref{i:thm:main} follows from the three results of
Theorem~\ref{thm:three}, which we state first. Section~\ref{sec:three} contains auxiliary
results on the fittest class and $(Y(\tau_n))_{n\ge0}$. Section~\ref{sec:conseq}
derives from Theorem~\ref{thm:three} that the time until the next click and
the growth of $\kappa_1(Y)$ until then are bounded uniformly in the initial
state, and that $(Y(\tau_n))_{n\ge0}$ is positive Harris recurrent.
Section~\ref{sec:proofmain} deduces Theorem~\ref{i:thm:main} from Theorem~\ref{thm:three} by a renewal
argument.
\begin{theorem}\label{thm:three}
There are constants $t_0<\infty$, $p_0>0$ and $R_1<\infty$ such that, with
$C:=\{y\in\mathcal S:\ \kappa_1(y)\le2R_1\}$
and $n_C:=\min\{n\ge1:Y(\tau_n)\in C\}$, the following
hold.
\begin{enumerate}[label=\textup{(\Alph*)},ref=\thetheorem\textup{(\Alph*)},leftmargin=*,itemsep=2pt]
\item $\Pp_y(\tau_1\le t_0)\ge p_0$ for
  every $y\in\mathcal S$.
\item\label{res:B} 
  $\Pp_y(n_C<\infty)=1$ for every $y\in\mathcal S$, and
  $\sup_{y\in C}\E_y\Bigl(\sum_{n<n_C}\bigl(1+\kappa_1(Y(\tau_n))\bigr)\Bigr)<\infty .$
\item\label{res:C} \emph{$C$ is petite.} There are $n_*\in\NN$,
  $\epsilon_*>0$ and a probability measure $\varphi_*$ on $\mathcal S$ with
  $\sum_{k=1}^{n_*}\Pp_y(Y(\tau_k)\in\cdot)\ge\epsilon_*\varphi_*(\cdot)$ for every
  $y\in C$.
\end{enumerate}
\end{theorem}
\noindent
Part \textup{(B)} is proved in Section~\ref{sec:return} and part \textup{(C)}
in Section~\ref{sec:minorisation}.
Part \textup{(A)} is Corollary~6.3 of \citet{AudiffrenPardoux2013}. 

\subsection{Auxiliary results}\label{sec:three}
This subsection collects the properties of the fittest class, of the clicks
and of $(Y(\tau_n))_{n\ge0}$ that are used in the rest of the paper. 

Lemma~\ref{lem:clicks} ensures that the objects of Section~\ref{sec:intro} are well
defined. 
\begin{lemma}\label{lem:clicks}
Let $x\in\mathbb S^\circ$. Then $\Pp_x$-almost surely:
\begin{enumerate}[leftmargin=*,itemsep=1pt]
\item[\textup{(a)}] $t\mapsto K^\ast(t)$ is finite, non-decreasing and
  right-continuous.
\item[\textup{(b)}] $Y(t)\in\mathcal S$ for every $t\ge0$.
\end{enumerate}
\end{lemma}
\begin{proof}
\begin{itemize}[leftmargin=0pt,itemindent=2.2em,labelsep=.5em,itemsep=4pt]
\item[\textup{(a)}] This is noted in
\citet{AudiffrenPardoux2013}.
\item[\textup{(b)}] $Y(t)\in\mathbb S^\circ$ by Theorem~\ref{hyp:S1}, and
$Y_0(t)=X_{K^\ast(t)}(t)>0$ by the definition of $K^\ast$.
\end{itemize}
\end{proof}
The state $X(t)$ is the state $Y(t)$ with all labels raised by $K^\ast(t)$.
Lemma~\ref{lem:shiftid} expresses this for the mean number of mutations, which transfers estimates for the continuous
process $\kappa_1(X)$ to $\kappa_1(Y)$.
\begin{lemma}[Shift identity]\label{lem:shiftid}
For every $x\in\mathbb S^\circ$ and every $m\in\Nz$,
$\kappa_1(\mathfrak s^mx)=\kappa_1(x)+m$. Moreover, for every $t\ge0$,
\begin{equation}\label{eq:decomp}
  \kappa_1(X(t))=K^\ast(t)+\kappa_1(Y(t)) .
\end{equation}
\end{lemma}
\begin{proof}
The first identity is
$\kappa_1(\mathfrak s^mx)=\sum_{j\ge0}(j+m)x_j=\kappa_1(x)+m$. The second
follows from it, because $X(t)=\mathfrak s^{K^\ast(t)}Y(t)$ by
\eqref{eq:Ydef}.
\end{proof}

A click is a jump of $K^\ast$. Lemma~\ref{lem:clickconf} shows that only finitely many
clicks occur in bounded time, so that the click times $\tau_1<\tau_2<\cdots$
are well defined, and it describes what happens to $Y$ at a click.
\begin{lemma}\label{lem:clickconf}
Let $x\in\mathbb S^\circ$. Then $\Pp_x$-almost surely:
\begin{enumerate}[leftmargin=*,itemsep=1pt]
\item[\textup{(a)}] The jump times of $K^\ast$ form an increasing sequence
  $\tau_1<\tau_2<\cdots$ without accumulation point.
\item[\textup{(b)}] Let
  $\Delta K^\ast_n:=K^\ast(\tau_n)-K^\ast(\tau_n-)\in\{1,2,\dots\}$ be the
  number of classes lost at the $n$-th click and $Y_k(\tau_n-)$ the left
  limit of $Y_k$ at $\tau_n$. Then
  \begin{equation*}
    Y_k(\tau_n)=Y_{k+\Delta K^\ast_n}(\tau_n-)\quad(k\ge0),\qquad
    Y_k(\tau_n-)=0\quad(k<\Delta K^\ast_n) .
  \end{equation*}
\item[\textup{(c)}]
  $\lim_{t\uparrow\tau_n}\kappa_1(Y(t))=\kappa_1(Y(\tau_n-))= \kappa_1(Y(\tau_n)) + \Delta K^\ast_n$.
\end{enumerate}
\end{lemma}
\begin{proof}
\begin{itemize}[leftmargin=0pt,itemindent=2.2em,labelsep=.5em,itemsep=4pt]
\item[\textup{(a)}] By \eqref{eq:decomp}, $K^\ast(t)\le\kappa_1(X(t))$, and
$\kappa_1(X)$ is continuous by Theorem~\ref{hyp:S1}, so $K^\ast$ is bounded on bounded intervals. By
Lemma~\ref{lem:clicks} it is integer-valued, non-decreasing and
right-continuous. Hence it has finitely many jumps on bounded intervals, each
of size at least $1$.
\item[\textup{(b)}] By \textup{(a)} there is $\varepsilon>0$ with
$K^\ast(t)=K^\ast(\tau_n-)$ for $t\in[\tau_n-\varepsilon,\tau_n)$. The paths
of each $X_j$ are continuous, which implies the claim.
\item[\textup{(c)}] We show
\begin{align*}
  \lim_{t\uparrow\tau_n}\kappa_1(Y(t))
  &\ \overset{\textup{(i)}}{=}\ \lim_{t\uparrow\tau_n}\kappa_1(X(t))-K^\ast(\tau_n-) = \kappa_1(X(\tau_n))-K^\ast(\tau_n-)\\
  &\ \overset{\textup{(ii)}}{=}\ \kappa_1(Y(\tau_n-))
  \ \overset{\textup{(iii)}}{=}\ \kappa_1(Y(\tau_n))+\Delta K^\ast_n .
\end{align*}

\firststep By \eqref{eq:decomp}, and because $K^\ast(t)=K^\ast(\tau_n-)$ for
$t<\tau_n$ close to $\tau_n$ by \textup{(a)}.

\step By definition, $Y_k(t)=X_{K^\ast(t)+k}(t)$. For $t<\tau_n$ close to
$\tau_n$ we have $K^\ast(t)=K^\ast(\tau_n-)$, and $X$ is continuous. Hence
$Y_k(\tau_n-)=X_{K^\ast(\tau_n-)+k}(\tau_n)$ for $k\ge0$, that is,
$X(\tau_n)=\mathfrak s^{K^\ast(\tau_n-)}Y(\tau_n-)$. Lemma~\ref{lem:shiftid}
with $m=K^\ast(\tau_n-)$ gives the equality.

\step By \textup{(b)},
$Y(\tau_n-)=\mathfrak s^{\Delta K^\ast_n}Y(\tau_n)$. Lemma~\ref{lem:shiftid}
with $m=\Delta K^\ast_n$ gives the equality.
\end{itemize}
\end{proof}
Between two clicks $\kappa_1(Y)$ can grow, and at a click it jumps down. The
estimates of Sections~\ref{sec:conseq} and~\ref{sec:return} need a bound for
$\kappa_1(Y)$ that holds across clicks. For this purpose we compare
$\kappa_1(Y)$ with $\widehat\kappa(t):=\kappa_1(X(t))-K^\ast(0)$. By
\eqref{eq:decomp},
\begin{equation}\label{eq:hatcount}
  \kappa_1(Y(t))\;=\;\widehat\kappa(t)-\bigl(K^\ast(t)-K^\ast(0)\bigr)\;\le\;\widehat\kappa(t)
  \qquad\text{for all }t\ge0 .
\end{equation}
Mutation raises $\widehat\kappa$ at rate $\lambda$ and selection lowers it.
Lemma~\ref{lem:runmax}, which is due to \citet{AudiffrenPardoux2013}, states that
$\widehat\kappa$ exceeds the line $\kappa_1(y)+\lambda t$ at most by a random
amount $\mathcal V$ whose tail is exponential and does not depend on the
initial state. Together with \eqref{eq:hatcount} it bounds $\kappa_1(Y)$ and
the number of lost classes at all times simultaneously.
\begin{lemma}\label{lem:runmax}
For $y\in\mathcal S$ put
$\mathcal V:=\sup_{t\ge0}\bigl(\widehat\kappa(t)-\kappa_1(y)-\lambda t\bigr)^+$
and $\kappa_*:=\frac1{2\alpha N}$. Then
\begin{equation}\label{d:eq:runmax}
  \Pp_y(\mathcal V>c)\le e^{-2\alpha Nc}\quad(c>0),\qquad
  \E_y(\mathcal V)\le\kappa_*,\qquad
  \E_y(\mathcal V^2)\le2\kappa_*^2 .
\end{equation}
\end{lemma}
\begin{proof}
The tail bound is Lemma~3.2 of \citet{AudiffrenPardoux2013} in the form of the
sentence that follows it, applied to
$\widehat\kappa(t)-\kappa_1(y)=\kappa_1(X(t))-\kappa_1(X(0))$. The two moment
bounds follow from
$\E_y(\mathcal V)=\int_0^\infty\Pp_y(\mathcal V>c)\,dc$ and
$\E_y(\mathcal V^2)=\int_0^\infty2c\,\Pp_y(\mathcal V>c)\,dc$.
\end{proof}
The goal of the rest of this subsection is to prove Lemma~\ref{lem:mrs}. It makes
precise that the path of $Y$ is a sequence of cycles between consecutive
clicks and that every cycle depends on the past only through its initial
state. Lemma~\ref{lem:mrs}\textup{(a)} is the Markov property of $Y$ at a stopping
time, which for $\varrho=\tau_n$ shows that $(Y(\tau_n))_{n\ge0}$ is a Markov
chain. Part \textup{(b)} allows us to apply the law of large numbers
(Theorem~\ref{mt:thm:lln}) to quantities that are computed from the cycles
between consecutive clicks, and part \textup{(c)} concerns the transition
function of $Y$.
\begin{lemma}\label{lem:mrs}
\begin{enumerate}[label=\textup{(\alph*)},ref=\thetheorem\textup{(\alph*)},leftmargin=*,itemsep=2pt]
\item\label{lem:renewal} Let $\varrho$ be
an almost surely finite stopping
time and $m:=\max\{n\ge0:\tau_n\le\varrho\}$. The click times of the process
$(Y(\varrho+u))_{u\ge0}$ are $\tau_{m+k}-\varrho$, $k\ge1$, and
\begin{equation}\label{eq:restart}
\begin{aligned}
  &\Pp\Bigl(\bigl((Y(\varrho+u))_{u\ge0},(\tau_{m+k}-\varrho)_{k\ge1}\bigr)\in\cdot
  \Bigm|\mathcal F_\varrho\Bigr)\\
  &\qquad=\;\Pp_{Y(\varrho)}\Bigl(\bigl((Y(u))_{u\ge0},(\tau_k)_{k\ge1}\bigr)\in\cdot\Bigr)
  \qquad\text{a.s.}
\end{aligned}
\end{equation}
\item\label{lem:extended} For $n\ge0$ let $S_n:=\tau_{n+1}-\tau_n$ be the
length of the $n$-th cycle and
$\xi_n(u):=Y\bigl(\tau_n+(u\wedge S_n)\bigr)$, $u\ge0$, the $n$-th cycle.
Let $D$ be the space of right-continuous paths in $\mathbb S$ with left
limits, with the Skorokhod topology and its Borel $\sigma$-field. Let
$d\in\mathbb N$, let $\Phi:[0,\infty)\times D\to[0,\infty]^d$ be measurable
and let $G_n:=\Phi(S_n,\xi_n)$ for $n\ge0$. If
$(Y(\tau_n))_{n\ge0}$ is positive Harris recurrent with invariant
probability measure $\widetilde\nu$, then $W_n:=(Y(\tau_n),G_{n-1})$ is positive Harris
recurrent, and its invariant probability measure $\overline\nu$ satisfies
\begin{equation}\label{eq:extint}
  \int g\,d\overline\nu\;=\;\int_{\mathcal S}\E_z\bigl(g(Y(\tau_1),G_0)\bigr)\,\widetilde\nu(dz)
  \qquad\text{for every measurable }g\ge0 .
\end{equation}
\item\label{lem:Ymarkov} For $y\in\mathcal S$, $t\ge0$ and a Borel set
$B\subseteq\mathcal S$ let $P_t(y,B):=\Pp_y(Y(t)\in B)$. Then
$y\mapsto P_t(y,B)$ is measurable and
\begin{equation}\label{erg:eq:markov}
  P_{t+s}(y,B)\ =\ \int P_t(y,dz)\,P_s(z,B)
  \qquad\text{for all }s,t\ge0\text{ and }y\in\mathcal S .
\end{equation}
\end{enumerate}
\end{lemma}
\begin{proof}
\begin{itemize}[leftmargin=0pt,itemindent=2.2em,labelsep=.5em,itemsep=4pt]
\item[\textup{(a)}]
For a path $w=(w(u))_{u\ge0}$ of $X$ let $F(w)$ be the pair that consists of
the process seen from the fittest class and of its click times, so that
$F(X)=\bigl((Y(u))_{u\ge0},(\tau_k)_{k\ge1}\bigr)$. Then, almost surely,
\begin{align*}
  &\Pp\Bigl(\bigl((Y(\varrho+u))_{u\ge0},(\tau_{m+k}-\varrho)_{k\ge1}\bigr)\in\cdot
  \Bigm|\mathcal F_\varrho\Bigr)
  \ \overset{\textup{(i)}}{=}\
  \Pp\Bigl(F\bigl((X(\varrho+u))_{u\ge0}\bigr)\in\cdot\Bigm|\mathcal F_\varrho\Bigr)\\
  &\qquad\overset{\textup{(ii)}}{=}\
  \Pp_{X(\varrho)}\bigl(F(X)\in\cdot\bigr)
  \ \overset{\textup{(iii)}}{=}\
  \Pp_{Y(\varrho)}\Bigl(F\bigl(\mathfrak s^{K^\ast(\varrho)}X\bigr)\in\cdot\Bigr)
  \ {=}\
  \Pp_{Y(\varrho)}\bigl(F(X)\in\cdot\bigr) .
\end{align*}

\firststep The fittest class of $X(\varrho+u)$ is $K^\ast(\varrho+u)$. Hence
the process $(X(\varrho+u))_{u\ge0}$ seen from the fittest class is
$(Y(\varrho+u))_{u\ge0}$, and its click times are the jump times of
$u\mapsto K^\ast(\varrho+u)$, which are $\tau_{m+k}-\varrho$, $k\ge1$.

\step The strong Markov property (Theorem~\ref{wp:thm:markov}) at $\varrho$.

\step The shift $\mathfrak s$ maps solutions of \eqref{eq:DS} to solutions.
With uniqueness (Theorem~\ref{hyp:S1}) this gives
$\Pp_{\mathfrak s^kz}=\Pp_z\circ(\mathfrak s^k)^{-1}$ for $k\in\Nz$ and
$z\in\mathbb S^\circ$. We apply this with $k=K^\ast(\varrho)$ and
$z=Y(\varrho)$, because $X(\varrho)=\mathfrak s^{K^\ast(\varrho)}Y(\varrho)$.

\item[\textup{(b)}]
Every coordinate of $Y$ is right-continuous with left limits
(Lemmas~\ref{lem:clicks} and~\ref{lem:clickconf}), so $\xi_n\in D$. The
paths take values in $\mathbb S$ because the left limit $Y(\tau_{n+1}-)$ of
$\xi_n$ at $S_n$ lies in $\mathbb S\setminus\mathcal S$. Let
$Q(z,\cdot):=\Pp_z\bigl((Y(\tau_1),G_0)\in\cdot\bigr)$ for
$z\in\mathcal S$ and $\overline\nu:=\int\widetilde\nu(dz)\,Q(z,\cdot)$, so
that \eqref{eq:extint} holds.

\pstep{Step 1: $(W_n)$ is a Markov chain with transition kernel $Q$}
The random variable $W_n$ is $\mathcal F_{\tau_n}$-measurable, and almost
surely
\begin{align*}
  \Pp\bigl(W_{n+1}\in\cdot\mid\mathcal F_{\tau_n}\bigr)
  &\ \overset{\textup{(i)}}{=}\
  \Pp\bigl((\xi_n(S_n),\Phi(S_n,\xi_n))\in\cdot\mid\mathcal F_{\tau_n}\bigr)
  \ \overset{\textup{(ii)}}{=}\
  \Pp_{Y(\tau_n)}\bigl((\xi_0(\tau_1),\Phi(\tau_1,\xi_0))\in\cdot\bigr)\\
  &\ \overset{\textup{(iii)}}{=}\
  \Pp_{Y(\tau_n)}\bigl((Y(\tau_1),G_0)\in\cdot\bigr)\ =\ Q(Y(\tau_n),\cdot) .
\end{align*}

\firststep By definition, $W_{n+1}=(Y(\tau_{n+1}),G_n)$ with
$Y(\tau_{n+1})=\xi_n(S_n)$ and $G_n=\Phi(S_n,\xi_n)$.

\step Part \textup{(a)} with $\varrho=\tau_n$. Then $m=n$ and
$Y(\varrho)=Y(\tau_n)$, and $(S_n,\xi_n)$ is the same function of the pair on the
left-hand side of \eqref{eq:restart} as $(\tau_1,\xi_0)$ is of the pair
$\bigl((Y(u))_{u\ge0},(\tau_k)_{k\ge1}\bigr)$.

\step $S_0=\tau_1$, $\xi_0(\tau_1)=Y(\tau_1)$ and $G_0=\Phi(S_0,\xi_0)$.

\pstep{Step 2: $\overline\nu$ is invariant for $Q$}
Let $P$ be the transition kernel of $(Y(\tau_n))_{n\ge0}$. Then
\[
  \overline\nu Q\ =\ \int\overline\nu(dz,dg)\,Q(z,\cdot)
  \ \overset{\textup{(i)}}{=}\ \int\widetilde\nu(dz)\,Q(z,\cdot)
  \ {=}\ \overline\nu .
\]

\firststep $Q(z,\cdot)$ does not depend on $g$, and the first marginal of
$\overline\nu$ is
$\overline\nu(\,\cdot\times[0,\infty]^d)=\int\widetilde\nu(dz)P(z,\cdot)=\widetilde\nu$.

\pstep{Step 3: every set $B$ with $\overline\nu(B)>0$ is visited infinitely
often, almost surely and from every initial state}
Since $\int Q(z,B)\,\widetilde\nu(dz)=\overline\nu(B)>0$, there is
$\varepsilon>0$ such that
$A:=\{z\in\mathcal S:\ Q(z,B)\ge\varepsilon\}$ satisfies $\widetilde\nu(A)>0$.
The chain $(Y(\tau_n))_{n\ge0}$ is Harris recurrent, and $\widetilde\nu$ is equivalent to
its maximal irreducibility measure (Theorem~\ref{mt:thm:inv}). Hence
$Y(\tau_n)\in A$ for infinitely many $n$, almost surely and from every initial
state. By Step~1, whenever $Y(\tau_n)\in A$, the next state $W_{n+1}$ lies in
$B$ with conditional probability
$\Pp\bigl(W_{n+1}\in B\mid\mathcal F_{\tau_n}\bigr)=Q(Y(\tau_n),B)\ge \varepsilon$.
So the chain $(W_n)$ is in $A\times[0,\infty]^d$ infinitely often, and from every
point of $A\times[0,\infty]^d$ it reaches $B$ in one step with probability at least
$\varepsilon$. By \citet[Theorem~9.1.3(i)]{MeynTweedie2009}, $W_n\in B$ for
infinitely many $n$, almost surely.

\pstep{Step 4: $(W_n)$ is positive Harris recurrent}
By Step~3 the chain is $\overline\nu$-irreducible. Its maximal
irreducibility measure is equivalent to
$\sum_{n\ge0}2^{-(n+1)}\,\overline\nu Q^n=\overline\nu$ by
Theorem~\ref{mt:prop:psi} and Step~2.
Hence the sets that are positive for the maximal irreducibility measure are
the sets $B$ with $\overline\nu(B)>0$, and by Step~3 each of them is
visited infinitely often from every initial state. This is Harris recurrence, and the chain is positive because
$\overline\nu$ is an invariant probability measure.
\item[\textup{(c)}] The measurability is part of the strong Markov property
(Theorem~\ref{wp:thm:markov}). Part \textup{(a)} at the deterministic time
$\varrho=t$ gives \eqref{erg:eq:markov} by taking expectations under $\Pp_y$.
\end{itemize}
\end{proof}

\subsection{Consequences of Theorem~\ref{thm:three}}\label{sec:conseq}
The renewal argument of Section~\ref{sec:proofmain} needs three facts, which
are derived here from Theorem~\ref{thm:three}. First, the mean time until the
next click is bounded uniformly in the initial state
(Proposition~\ref{prop:A2}). This makes the mean length of a cycle under the
invariant measure finite. Second, the maximum of $\kappa_1(Y)$ before the
next click exceeds its initial value by at most a constant in expectation
(Proposition~\ref{prop:A3}). This makes the number of classes lost at a click
integrable. Third, $(Y(\tau_n))_{n\ge0}$ is positive Harris recurrent
(Proposition~\ref{prop:concl}), so that the law of large numbers for Markov
chains applies.

\begin{proposition}[Consequences of {\citet[Corollary~6.3]{AudiffrenPardoux2013}}]
Let $t_0$ and $p_0$ be as in Theorem~\ref{thm:three}.
\begin{enumerate}[label=\textup{(\alph*)},ref=\thetheorem\textup{(\alph*)},leftmargin=*,itemsep=2pt]
\item\label{prop:A2} For every $y\in\mathcal S$ and $n\in\Nz$, $\Pp_y(\tau_1>nt_0)\ \le\ (1-p_0)^n \text{ and }
  \E_y(\tau_1)\ \le\ \frac{t_0}{p_0}. $
\item\label{prop:A3} For every $y\in\mathcal S$
\begin{equation}\label{eq:A3bound}
  \E_y\Bigl(\sup_{0\le s<\tau_1}\kappa_1(Y(s))\Bigr)
  \ \le\ \kappa_1(y)+\frac{\lambda t_0}{p_0}+\frac1{2\alpha N} .
\end{equation}
\end{enumerate}
\end{proposition}
\begin{proof}
\begin{itemize}[leftmargin=0pt,itemindent=2.2em,labelsep=.5em,itemsep=4pt]
\item[\textup{(a)}] By Lemma~\ref{lem:renewal} at the time $nt_0$ and
\citet[Corollary~6.3]{AudiffrenPardoux2013},
\begin{align*}
  \Pp_y\bigl(\tau_1>(n+1)t_0\bigr)
  &=\E_y\bigl(\mathbf 1_{\{\tau_1>nt_0\}}\Pp_{Y(nt_0)}(\tau_1>t_0)\bigr)\\
  &\le(1-p_0)\,\Pp_y(\tau_1>nt_0)\le(1-p_0)^{n+1},\\
  \E_y(\tau_1)&=\int_0^\infty\Pp_y(\tau_1>t)\,dt
  \le t_0\sum_{n\ge0}\Pp_y(\tau_1>nt_0)\le\frac{t_0}{p_0} .
\end{align*}
\item[\textup{(b)}] With $\mathcal V$ as in Lemma~\ref{lem:runmax}, \eqref{eq:hatcount} gives
$\sup_{0\le s<\tau_1}\kappa_1(Y(s))\le \kappa_1(y)+\lambda\tau_1+\mathcal V$.
Taking expectations and inserting Proposition~\ref{prop:A2} and
\eqref{d:eq:runmax} gives \eqref{eq:A3bound}.
\end{itemize}
\end{proof}
Theorem~\ref{thm:three} \textup{(B)} and \textup{(C)} give positive Harris recurrence.
\begin{proposition}\label{prop:concl}
$(Y(\tau_n))_{n\ge0}$ is positive Harris recurrent, with a unique invariant
probability measure $\widetilde\nu$, and $\int\kappa_1\,d\widetilde\nu<\infty$.
\end{proposition}
\begin{proof}
We apply Theorem~\ref{d:thm:MT} to $(Y(\tau_n))_{n\ge0}$ on $\mathcal S$ with
the set $C$ of Theorem~\ref{thm:three} and the function $1+\kappa_1$ in the place of $f$. Its hypotheses hold: $\mathcal S$ is
a Borel subset of the Polish space of probability measures on $\Nz$ and hence
countably generated, $1+\kappa_1\ge1$ is measurable, $C$ is petite by
Theorem~\ref{res:C}, and \textup{(H1)} and \textup{(H2)} are the two
assertions of Theorem~\ref{res:B}. The theorem gives positive Harris
recurrence and a unique invariant probability measure $\widetilde\nu$ with
$\int\kappa_1\,d\widetilde\nu\le \int(1+\kappa_1)\,d\widetilde\nu<\infty$.
\end{proof}

\subsection{Proof of Theorem~\ref{i:thm:main}}\label{sec:proofmain}

Let $\widetilde\nu$ be the invariant probability measure of $(Y(\tau_n))_{n\ge0}$
and put
\[
  \overline T:=\int_{\mathcal S}\E_y(\tau_1)\,\widetilde\nu(dy),\qquad
  \overline{\Delta K}:=\int_{\mathcal S}\E_y\bigl(\Delta K^\ast_1\bigr)\,\widetilde\nu(dy).
\]
Define $\gamma:=\frac{\overline{\Delta K}}{\overline T}.$

\pstep{Step 1: $\overline T>0$, and the integrals are finite}
For every $y\in\mathcal S$ we have $X_0(0)=y_0>0$, and $X_0$ is continuous,
so $\Pp_y(\tau_1>0)=1$ and $\E_y(\tau_1)>0$. Hence $\overline T>0$. Moreover
\begin{align}
  \overline T
  &\ \le\ \sup_{y\in\mathcal S}\E_y(\tau_1)
  \ \overset{\textup{(i)}}{\le}\ \frac{t_0}{p_0}\ <\ \infty ,
  \notag\\
  \int_{\mathcal S}\E_y\Bigl(\sup_{s<\tau_1}\kappa_1(Y(s))\Bigr)\widetilde\nu(dy)
  &\ \overset{\eqref{eq:A3bound}}{\le}\ \int\kappa_1\,d\widetilde\nu+\frac{\lambda t_0}{p_0}+\frac1{2\alpha N}
  \ \overset{\textup{(ii)}}{<}\ \infty .
  \label{eq:supint}
\end{align}
Here \textup{(i)} is Proposition~\ref{prop:A2} and \textup{(ii)} is
Proposition~\ref{prop:concl}.

\pstep{Step 2: it suffices to consider $x\in\mathcal S$}
Let $x\in\mathbb S^\circ$ and $k:=K^\ast(0)$. Then $x=\mathfrak s^ky$ with
$y\in\mathcal S$. The shift $\mathfrak s$ maps solutions of \eqref{eq:DS} to
solutions, and the solution is unique in law (Theorem~\ref{hyp:S1}), so
$\Pp_x=\Pp_y\circ(\mathfrak s^k)^{-1}$. Shifting all labels by $k$ changes
neither the click times nor $K^\ast(t)-K^\ast(0)$. Hence the claim for $y$
implies the claim for $x$, and from now on $K^\ast(0)=0$.

\pstep{Step 3: the cycle lengths and the numbers of lost classes form a
positive Harris recurrent chain}
By Lemma~\ref{lem:clickconf}\textup{(b)}, $\Delta K^\ast_{n+1}$ is the number
of leading zeros of $\xi_n(S_n-)$, hence a measurable function of
$(S_n,\xi_n)$. Lemma~\ref{lem:extended} with
$G_n:=(S_n,\Delta K^\ast_{n+1})$ and Proposition~\ref{prop:concl} show that
$W_n=(Y(\tau_n),S_{n-1},\Delta K^\ast_n)$ is a positive Harris recurrent Markov
chain with invariant probability measure $\overline\nu$. The two coordinates
that we need are integrable with respect to $\overline\nu$:
\begin{align*}
  \int s\,\overline\nu(dy,ds,dj)
  &\ \overset{\eqref{eq:extint}}{=}\ \int_{\mathcal S}\E_y(\tau_1)\,\widetilde\nu(dy)
  \ =\ \overline T\ <\ \infty ,\\
  1\ \overset{\textup{(i)}}{\le}\ \int j\,\overline\nu(dy,ds,dj)
  &\ \overset{\eqref{eq:extint}}{=}\ \int_{\mathcal S}\E_y(\Delta K^\ast_1)\,\widetilde\nu(dy)
  \ =\ \overline{\Delta K}\\
  &\ \overset{\textup{(ii)}}{\le}\ \int_{\mathcal S}\E_y\bigl(\kappa_1(Y(\tau_1-))\bigr)\,\widetilde\nu(dy)\\
  &\ \overset{\textup{(iii)}}{\le}\ \int_{\mathcal S}\E_y\Bigl(\sup_{s<\tau_1}\kappa_1(Y(s))\Bigr)\widetilde\nu(dy)
  \ \overset{\eqref{eq:supint}}{<}\ \infty .
\end{align*}
Here \textup{(i)} holds because at least one class is lost at a click,
\textup{(ii)} because
$\kappa_1(Y(\tau_1-))=\kappa_1(Y(\tau_1))+\Delta K^\ast_1\ge\Delta K^\ast_1$ by
Lemma~\ref{lem:clickconf}\textup{(c)}, and \textup{(iii)} because
$\kappa_1(Y(\tau_1-))$ is the limit of $\kappa_1(Y(s))$ for $s\uparrow\tau_1$
by Lemma~\ref{lem:clickconf}\textup{(c)}.

\pstep{Step 4: the law of large numbers along the clicks}
By Step~3, Theorem~\ref{mt:thm:lln} applies to the chain $(W_n)$ and to the
two functions $(y,s,j)\mapsto s$ and $(y,s,j)\mapsto j$. Since
$\tau_n=\sum_{k<n}S_k$ and $K^\ast(\tau_n)=\sum_{k\le n}\Delta K^\ast_k$, it
gives, from every initial state,
\[
  \frac{\tau_n}{n}\ \conv{n\to\infty}{\text{a.s.}}\ \overline T ,
  \qquad
  \frac{K^\ast(\tau_n)}{n}\ \conv{n\to\infty}{\text{a.s.}}\ \overline{\Delta K} .
\]

\pstep{Step 5: from the number of clicks to time}
Let $n(t):=\max\{n:\tau_n\le t\}$ be the number of clicks up to time $t$. It
is finite by Lemma~\ref{lem:clickconf}\textup{(a)}, and $n(t)\to\infty$ for
$t\to\infty$ because every $\tau_n$ is finite. Since
$\tau_{n(t)}\le t<\tau_{n(t)+1}$ and $K^\ast$ is constant between clicks,
Step~4 gives
\begin{equation*}
  \frac{\tau_{n(t)}}{n(t)}\ \le\ \frac{t}{n(t)}\ <\ \frac{\tau_{n(t)+1}}{n(t)},
  \qquad\text{which implies}\qquad
  \frac{t}{n(t)}\ \conv{t\to\infty}{\text{a.s.}}\ \overline T ,
\end{equation*}
and therefore, since $\overline T>0$ by Step~1, the claim is proven.

\section{Proof of Theorem~\ref{res:B}}\label{sec:return}
Both the proof of Theorem~\ref{res:B} and the proof of
Theorem~\ref{res:C} in Section~\ref{sec:minorisation} rest on two results of
\citet{MarianiPardouxVelleret2025}.
Theorem~\ref{thm:MPV} states a slight extension of them in our notation.
\begin{theorem}\label{thm:MPV}
There are constants $m<\infty$ and $y_E>0$ such that the set
\[
  E:=\Bigl\{x\in\mathcal S:\ \sum_{k\ge0}k^3x_k\le m,\ x_j\ge y_E\text{ for all }j\le\lfloor m\rfloor+1\Bigr\}
\]
and the time $\sigma_E:=\inf\{t\ge0:Y(t)\in E\}$ have the following
properties.
\begin{enumerate}[label=\textup{(\alph*)},ref=\thetheorem\textup{(\alph*)},leftmargin=*,itemsep=2pt]
\item For every $z\in\mathcal S$ the following hold.
  \begin{enumerate}[label=\textup{(\roman*)},ref=\thetheorem\textup{(a)(\roman*)},leftmargin=*,itemsep=1pt]
  \item\label{mpv:tail}
    $\Pp_z\bigl(\sigma_E\wedge\tau_1>\frac n{8\lambda}\bigr)\le2^{-n}$ for
    every $n\in\Nz$.
  \item\label{mpv:mean}
    $\E_z\bigl(\sigma_E\wedge\tau_1\bigr)\le\frac1{4\lambda}$.
  \item\label{mpv:inE} $Y(\sigma_E)\in E$ $\Pp_z$-almost surely on
    $\{\sigma_E<\infty\}$.
  \end{enumerate}
\item\label{mpv:b} For every $b>0$ there are $t_b>0$, $c_b>0$ and a
  probability measure $\zeta_b$ on $\mathcal S$ such that
  $\Pp_z\bigl(X(t_b)\in B,\ \tau_1>t_b\bigr)\ge c_b\,\zeta_b(B)$
  for every $z\in\mathcal S$ with $z_0\ge b$ and every Borel set
  $B\subseteq\mathcal S$.
\end{enumerate}
\end{theorem}
The proof is given in Appendix~\ref{app:mpv}.

We define some notation that we need in the rest of this section. With $t_0$ and $p_0$ as in
Theorem~\ref{thm:three} and $\kappa_*$ as in Lemma~\ref{lem:runmax}, let
$R_0:=m^{1/3}$ and $R_1:=R_0+\frac{\lambda t_0}{p_0}+\kappa_*$. This $R_1$ is
the constant of Theorem~\ref{thm:three}. By Jensen's inequality,
\begin{equation}\label{eq:EinR0}
  \kappa_1(x)\ \le\ \Bigl(\sum_{k\ge0}k^3x_k\Bigr)^{1/3}\ \le\ R_0
  \qquad\forall x\in E .
\end{equation}
Theorem~\ref{res:B} follows from Theorem~\ref{d:thm:freg}, which bounds the
mean of the sum of $1+\kappa_1(Y(\tau_n))$ over the clicks up to the return
to $C$ from an arbitrary initial state.
\begin{theorem}[Return to $C$]\label{d:thm:freg}
Let $C$ and $n_C$ be as in Theorem~\ref{thm:three}. Then
\begin{equation*}
  \E_y\Bigl(\sum_{n=0}^{n_C-1}\bigl(1+\kappa_1(Y(\tau_n))\bigr)\Bigr)\ \le\
  \mathfrak c\,\bigl(1+\kappa_1(y)^2\bigr)
  \qquad\text{for every }y\in\mathcal S .
\end{equation*}
\end{theorem}
The proof of Theorem \ref{d:thm:freg} has four steps.
\begin{enumerate}[label=\textup{Step \Roman*.},leftmargin=*,itemsep=2pt]
\item From every state, $Y$ enters $E$ or the ratchet
  clicks after a time of mean at most $\frac1{4\lambda}$
  (Theorem~\ref{mpv:mean}).
\item We call the part of the path up to the first click at or after the
  time $\sigma_E$ a descent. The mean number of clicks of a
  descent is at most linear in $\kappa_1(y)$, and at its end $\kappa_1$ has
  bounded first and second moments (Theorem~\ref{thm:descent}).
\item The sum of $1+\kappa_1(Y(\tau_n))$ over the clicks of a descent has a mean
  that is at most quadratic in $\kappa_1(y)$
  (Proposition~\ref{d:prop:sum}).
\item By Step~II and Markov's inequality a descent ends in $C$ with
  probability at least $\frac12$. Iterating descents gives
  Theorem~\ref{d:thm:freg}, which is proved at the end of this section.
\end{enumerate}

Theorem~\ref{thm:descent}, Proposition~\ref{d:prop:sum} and the proof of Theorem~\ref{d:thm:freg} use the following notation. Let $y\in\mathcal S$ and
$\ell:=\kappa_1(y)$. Since $K^\ast(0)=0$, \eqref{eq:hatcount} reads
\begin{equation}\label{d:eq:count}
  \kappa_1(Y(t))\;=\;\widehat\kappa(t)-K^\ast(t),\qquad
  K^\ast(t)\;\le\;\widehat\kappa(t) .
\end{equation}
Let
$\mathcal K:=\#\{n\ge1:\tau_n<\sigma_E\}$ and $n_E:=\mathcal K+1$
be the number of clicks before $\sigma_E$ and the index of the first click
at or after $\sigma_E$, so that a descent is the part of the path up to
the click $\tau_{n_E}$. By the definition of $\mathcal V$ in
Lemma~\ref{lem:runmax}, $\widehat\kappa(t)\le\ell+\lambda t+\mathcal V$ for
all $t$. By
Proposition~\ref{prop:A2},
\begin{equation}\label{d:eq:Tstar}
  \sup_{y\in\mathcal S}\E_y(\tau_1^2)
  \le2t_0^2\sum_{n\ge0}(n+1)(1-p_0)^n=\frac{2t_0^2}{p_0^2} .
\end{equation}
Set $d_0:=\tfrac43\bigl(\tfrac14+\kappa_*\bigr)$ and
$\Lambda_0:=\frac{1+d_0}{4\lambda}$.

\begin{definition}
Put $\zeta_0:=0$ and, recursively,
\[
  \zeta_{k+1}:=
  \begin{cases}
    \sigma_E\wedge\inf\bigl\{t>\zeta_k:\ K^\ast(t)>K^\ast(\zeta_k)\bigr\},
      &\text{on }\{\zeta_k<\sigma_E\},\\[2pt]
    \zeta_k, &\text{on }\{\zeta_k=\sigma_E\}.
  \end{cases}
\]
\end{definition}

We first conduct Step~II (Theorem~\ref{thm:descent}).
\begin{theorem}[The descent of $\kappa_1(Y)$]\label{thm:descent}
\begin{enumerate}[label=\textup{(\alph*)},ref=\thetheorem\textup{(\alph*)},leftmargin=*,itemsep=2pt]
\item  For every $y\in\mathcal S$, with $\ell=\kappa_1(y)$,
\begin{align}
  \E_y(\mathcal K)\ &\le\ \tfrac43\bigl(\ell+\tfrac14+\kappa_*\bigr)\ =\ \tfrac43\ell+d_0 , \label{d:eq:Kbound}\\
  \E_y(\sigma_E)\ &\le\ \frac{1+\E_y(\mathcal K)}{4\lambda}
  \ \le\ \frac\ell{3\lambda}+\Lambda_0 . \label{d:eq:sigbound}
\end{align}
\item\label{d:prop:endpoint} Let
$Q_2:=3\bigl(R_0^2+\frac{2\lambda^2t_0^2}{p_0^2}+2\kappa_*^2\bigr)$.
Then for every $y\in\mathcal S$,
\begin{equation}\label{d:eq:endpoint}
  \E_y(n_E)\ \le\ \tfrac43\kappa_1(y)+d_0+1,\qquad
  \E_y\bigl(\kappa_1(Y(\tau_{n_E}))\bigr)\ \le\ R_1,\qquad
  \E_y\bigl(\kappa_1(Y(\tau_{n_E}))^2\bigr)\ \le\ Q_2 .
\end{equation}
\end{enumerate}
\end{theorem}
\begin{proof}
\begin{itemize}[leftmargin=0pt,itemindent=2.2em,labelsep=.5em,itemsep=4pt]
\item[\textup{(a)}] Let $n\ge1$ and $a_n:=\E_y\bigl(\mathcal K\wedge(n-1)\bigr)$.
We show
\begin{align}
  \E_y(\zeta_n)
  &\ =\ \sum_{k=0}^{n-1}\E_y\Bigl(\mathbf 1_{\{\zeta_k<\sigma_E\}}\,
     \E\bigl(\zeta_{k+1}-\zeta_k\mid\mathcal F_{\zeta_k}\bigr)\Bigr)
  \ \overset{\textup{(i)}}{\le}\ \frac1{4\lambda}\sum_{k=0}^{n-1}\Pp_y(\zeta_k<\sigma_E)\notag\\
  &\ \le\ \frac1{4\lambda}\sum_{k=0}^{n-1}\Pp_y(\mathcal K\ge k)
  \ =\ \frac{1+a_n}{4\lambda} ,\label{d:eq:zetan}\\
  a_n
  &\ \le\ \E_y\bigl(K^\ast(\zeta_n)\bigr)
  \ \overset{\eqref{d:eq:count}}{\le}\ \E_y\bigl(\widehat\kappa(\zeta_n)\bigr)
  \ \overset{\textup{(ii)}}{\le}\ \ell+\lambda\,\E_y(\zeta_n)+\kappa_*
  \ \overset{\eqref{d:eq:zetan}}{\le}\ \ell+\tfrac14(1+a_n)+\kappa_* .\notag
\end{align}
Since $a_n\le n-1<\infty$, the second chain gives
$a_n\le\tfrac43\bigl(\ell+\tfrac14+\kappa_*\bigr)=\tfrac43\ell+d_0$ for every
$n$, and therefore
\begin{align*}
  \E_y(\mathcal K)&\ =\ \lim_{n\to\infty}a_n\ \le\ \tfrac43\ell+d_0 ,\\
  \E_y(\sigma_E)&\ \overset{\textup{(iii)}}{=}\ \lim_{n\to\infty}\E_y(\zeta_n)
  \ \overset{\eqref{d:eq:zetan}}{\le}\ \frac{1+\E_y(\mathcal K)}{4\lambda}
  \ \le\ \frac{1+\tfrac43\ell+d_0}{4\lambda}\ =\ \frac\ell{3\lambda}+\Lambda_0 .
\end{align*}

\firststep On $\{\zeta_k<\sigma_E\}$ the time $\zeta_{k+1}$ is the first time
after $\zeta_k$ at which $Y\in E$ or a click occurs. By
Lemma~\ref{lem:renewal} at $\zeta_k$, given $\mathcal F_{\zeta_k}$ the time
$\zeta_{k+1}-\zeta_k$ has the law of $\sigma_E\wedge\tau_1$ under
$\Pp_{Y(\zeta_k)}$, and its mean is at most $\frac1{4\lambda}$ by
Theorem~\ref{mpv:mean}.

\step $\widehat\kappa(t)\le\ell+\lambda t+\mathcal V$ for all $t$, and
$\E_y(\mathcal V)\le\kappa_*$ by Lemma~\ref{lem:runmax}.

\step Since $\E_y(\mathcal K)<\infty$, we have $\mathcal K<\infty$ almost
surely, so $\zeta_n=\sigma_E$ for $n>\mathcal K$, and the equality
follows by monotone convergence.
\item[\textup{(b)}] Since $n_E=\mathcal K+1$,
$\E_y(n_E)\overset{\eqref{d:eq:Kbound}}{\le}\tfrac43\kappa_1(y)+d_0+1$. Let
\[
  S:=\tau_{n_E}-\sigma_E\ \ge\ 0,\qquad
  \mathcal V':=\sup_{t\ge\sigma_E}\bigl(\widehat\kappa(t)-\widehat\kappa(\sigma_E)
  -\lambda(t-\sigma_E)\bigr)^+ .
\]
We show that on $\{S>0\}$
\begin{align*}
  \kappa_1(Y(\tau_{n_E}))
  &\ \overset{\textup{(i)}}{\le}\ \kappa_1\bigl(Y(\tau_{n_E}-)\bigr)-1
  \ \overset{\textup{(ii)}}{=}\ \kappa_1(Y(\sigma_E))+\widehat\kappa(\tau_{n_E})-\widehat\kappa(\sigma_E)-1\\
  &\ \overset{\textup{(iii)}}{\le}\ R_0+\lambda S+\mathcal V' ,\\
  \E_y\bigl(\kappa_1(Y(\tau_{n_E}))\bigr)
  &\ \overset{\textup{(iv)}}{\le}\ R_0+\frac{\lambda t_0}{p_0}+\kappa_*\ =\ R_1,\\
  \E_y\bigl(\kappa_1(Y(\tau_{n_E}))^2\bigr)
  &\ \overset{\textup{(v)}}{\le}\ 3\bigl(R_0^2+\frac{2\lambda^2t_0^2}{p_0^2}+2\kappa_*^2\bigr)\ =\ Q_2 .
\end{align*}

\firststep By Lemma~\ref{lem:clickconf}\textup{(c)}, because at least one
class is lost at the click $\tau_{n_E}$.

\step There is no click in $[\sigma_E,\tau_{n_E})$, so $K^\ast$ is
constant on this interval. By \eqref{eq:hatcount} the difference
$\kappa_1(Y(t))-\widehat\kappa(t)$ is constant there, and $\widehat\kappa$ is
continuous.

\step By \eqref{d:eq:sigbound}, $\sigma_E<\infty$ almost surely, and
$Y(\sigma_E)\in E$ by Theorem~\ref{mpv:inE}, so
$\kappa_1(Y(\sigma_E))\le R_0$ by \eqref{eq:EinR0}. The increment of
$\widehat\kappa$ is at most $\lambda S+\mathcal V'$ by the definition of
$\mathcal V'$.

\step On $\{S=0\}$ we have $Y(\tau_{n_E})=Y(\sigma_E)$, so
$\kappa_1(Y(\tau_{n_E}))\le R_0+\lambda S+\mathcal V'$ holds in both cases. By
Lemma~\ref{lem:renewal} at $\sigma_E$, $S$ is at most the first click time
of the process $(Y(\sigma_E+u))_{u\ge0}$, and $\mathcal V'$ is the quantity
$\mathcal V$ of Lemma~\ref{lem:runmax} for this process. Hence, by
Proposition~\ref{prop:A2}, \eqref{d:eq:Tstar} and \eqref{d:eq:runmax},
\begin{gather*}
  \E\bigl(S\mid\mathcal F_{\sigma_E}\bigr)\le \frac{t_0}{p_0},\qquad
  \E\bigl(S^2\mid\mathcal F_{\sigma_E}\bigr)\le \frac{2t_0^2}{p_0^2},\\
  \E\bigl(\mathcal V'\mid\mathcal F_{\sigma_E}\bigr)\le\kappa_*,\qquad
  \E\bigl((\mathcal V')^2\mid\mathcal F_{\sigma_E}\bigr)\le2\kappa_*^2 .
\end{gather*}

\step By the bounds of \textup{(iv)} and $(a+b+c)^2\le3(a^2+b^2+c^2)$.
\end{itemize}
\end{proof}
We continue with Step~III (Proposition~\ref{d:prop:sum}).
\begin{proposition}[The sum of $1+\kappa_1$ over one descent]\label{d:prop:sum}
For every $y\in\mathcal S$ and with $\ell=\kappa_1(y)$,
\begin{equation}\label{d:eq:Psi}
  \E_y\Bigl(\sum_{n=0}^{n_E-1}\bigl(1+\kappa_1(Y(\tau_n))\bigr)\Bigr)\ \le\
  \mathfrak c\,(1+\ell^2) .
\end{equation}
\end{proposition}
\begin{proof}
Fix $n\ge1$ and write $\Delta_k:=\zeta_{k+1}-\zeta_k$, so that
$\zeta_n=\sum_{k<n}\Delta_k$. The proof of \eqref{d:eq:Psi} needs a bound for
$\E_y(\sigma_E^2)$, because both the number of clicks before $\sigma_E$ and
the values of $\kappa_1(Y)$ at these clicks grow with $\sigma_E$. We obtain it
from a bound for the second moment of $\zeta_n$ that does not depend on $n$:
\begin{align*}
  \E_y(\zeta_n^2)
  &\ \overset{\textup{(i)}}{=}\ \E_y\Bigl(\sum_{k<n}\Delta_k^2\Bigr)
   +2\sum_{k<n}\E_y\bigl(\Delta_k(\zeta_n-\zeta_{k+1})\bigr)\\
  &\ \overset{\textup{(ii)}}{\le}\ \E_y\Bigl(\sum_{k<n}\Delta_k^2\Bigr)
   +2\sum_{k<n}\E_y\Bigl(\Delta_k\Bigl(\frac{\kappa_1(Y(\zeta_{k+1}))}{3\lambda}+\Lambda_0\Bigr)\Bigr)\\
  &\ \overset{\textup{(iii)}}{\le}\ \E_y\Bigl(\sum_{k<n}\Delta_k^2\Bigr)
   +2\bigl(\tfrac\ell{3\lambda}+\Lambda_0\bigr)\,\E_y(\zeta_n)
   +\tfrac2{3\lambda}\E_y(\zeta_n\mathcal V)
   +\tfrac23\,\E_y\Bigl(\sum_{k<n}\Delta_k\zeta_{k+1}\Bigr)\\
  &\ \overset{\textup{(iv)}}{=}\ \tfrac43\,\E_y\Bigl(\sum_{k<n}\Delta_k^2\Bigr)
   +2\bigl(\tfrac\ell{3\lambda}+\Lambda_0\bigr)\,\E_y(\zeta_n)
   +\tfrac2{3\lambda}\E_y(\zeta_n\mathcal V)
   +\tfrac13\E_y(\zeta_n^2)\\
  &\ \overset{\textup{(v)}}{\le}\ \tfrac43\,\E_y\Bigl(\sum_{k<n}\Delta_k^2\Bigr)
   +2\bigl(\tfrac\ell{3\lambda}+\Lambda_0\bigr)\,\E_y(\zeta_n)
   +\frac{4\kappa_*^2}{3\lambda^2}+\tfrac12\E_y(\zeta_n^2)\\
  &\ \overset{\textup{(vi)}}{\le}\ \tfrac{8t_0^2}{3p_0^2}\bigl(1+\tfrac43\ell+d_0\bigr)
   +2\bigl(\tfrac\ell{3\lambda}+\Lambda_0\bigr)^2
   +\frac{4\kappa_*^2}{3\lambda^2}+\tfrac12\E_y(\zeta_n^2) .
\end{align*}

\firststep Since $\zeta_n-\zeta_{k+1}=\sum_{k<j<n}\Delta_j$, we have
$\zeta_n^2=\sum_{k<n}\Delta_k^2+2\sum_{k<n}\Delta_k(\zeta_n-\zeta_{k+1})$.

\step $\Delta_k$ is $\mathcal F_{\zeta_{k+1}}$-measurable. On
$\{\zeta_{k+1}=\sigma_E\}$ we have $\zeta_n-\zeta_{k+1}=0$. On
$\{\zeta_{k+1}<\sigma_E\}$ the time $\zeta_n-\zeta_{k+1}$ is at most the
time $\sigma_E$ of the process $(Y(\zeta_{k+1}+u))_{u\ge0}$, so
Lemma~\ref{lem:renewal} and \eqref{d:eq:sigbound} give
$\E_y\bigl(\zeta_n-\zeta_{k+1}\mid\mathcal F_{\zeta_{k+1}}\bigr)
\le\frac{\kappa_1(Y(\zeta_{k+1}))}{3\lambda}+\Lambda_0$.

\step By \eqref{d:eq:count} and the definition of $\mathcal V$,
$\kappa_1(Y(\zeta_{k+1}))\le\widehat\kappa(\zeta_{k+1})\le\ell+\lambda\zeta_{k+1}+\mathcal V$,
and $\sum_{k<n}\Delta_k=\zeta_n$.

\step Since $\zeta_{k+1}=\sum_{j\le k}\Delta_j$, we have
$\sum_{k<n}\Delta_k\zeta_{k+1}=\frac12\bigl(\zeta_n^2+\sum_{k<n}\Delta_k^2\bigr)$.

\step By
$\frac2{3\lambda}\zeta_n\mathcal V\le\frac16\zeta_n^2+\frac2{3\lambda^2}\mathcal V^2$
and $\E_y(\mathcal V^2)\le2\kappa_*^2$ from \eqref{d:eq:runmax}.

\step On $\{\mathcal K\ge k\}$ the time $\Delta_k$ is at most the first click
time of the process $(Y(\zeta_k+u))_{u\ge0}$, and $\Delta_k=0$ otherwise. By
Lemma~\ref{lem:renewal} and \eqref{d:eq:Tstar},
$\E_y\bigl(\Delta_k^2\mid\mathcal F_{\zeta_k}\bigr)\le \frac{2t_0^2}{p_0^2}\,\mathbf 1_{\{\mathcal K\ge k\}}$,
and therefore
$\E_y\bigl(\sum_{k<n}\Delta_k^2\bigr)\le \frac{2t_0^2}{p_0^2}\bigl(1+\E_y(\mathcal K)\bigr)
\overset{\eqref{d:eq:Kbound}}{\le}\frac{2t_0^2}{p_0^2}\bigl(1+\tfrac43\ell+d_0\bigr)$.
Moreover
$\E_y(\zeta_n)\le\E_y(\sigma_E)\overset{\eqref{d:eq:sigbound}}{\le}\frac\ell{3\lambda}+\Lambda_0$.

\smallskip\noindent
Since
$\E_y(\zeta_n^2)\le n\sum_{k<n}\E_y(\Delta_k^2)\le \frac{2n^2t_0^2}{p_0^2}<\infty$ by
\textup{(vi)}, we may subtract $\frac12\E_y(\zeta_n^2)$ on both sides. The
resulting bound does not depend on $n$, and $\zeta_n\uparrow\sigma_E$ for
$n\to\infty$, so monotone convergence gives
\begin{equation}\label{d:eq:sig2}
  \E_y(\sigma_E^2)\ \le\ \tfrac{16t_0^2}{3p_0^2}\bigl(1+\tfrac43\ell+d_0\bigr)
   +4\bigl(\tfrac\ell{3\lambda}+\Lambda_0\bigr)^2+\frac{8\kappa_*^2}{3\lambda^2}
  \ \le\ \mathfrak c\,(1+\ell^2) .
\end{equation}
With $G:=\ell+\lambda\sigma_E+\mathcal V$ we now show \eqref{d:eq:Psi}:
\begin{align*}
  \E_y\Bigl(\sum_{n=0}^{n_E-1}\bigl(1+\kappa_1(Y(\tau_n))\bigr)\Bigr)
  &\ \overset{\textup{(vii)}}{=}\ \E_y(n_E)+\E_y\Bigl(\sum_{n=0}^{\mathcal K}\kappa_1(Y(\tau_n))\Bigr)\\
  &\ \overset{\textup{(viii)}}{\le}\ \E_y(n_E)+\E_y\bigl((\mathcal K+1)G\bigr)\\
  &\ \overset{\textup{(ix)}}{\le}\ \E_y(n_E)+\E_y(G^2)+\E_y(G)\\
  &\ \overset{\textup{(x)}}{\le}\ \bigl(\tfrac43\ell+d_0+1\bigr)
   +\bigl(3\ell^2+3\lambda^2\,\E_y(\sigma_E^2)+6\kappa_*^2\bigr)\\
  &\qquad+\bigl(\ell+\tfrac13\ell+\lambda\Lambda_0+\kappa_*\bigr)\\
  &\ \overset{\eqref{d:eq:sig2}}{\le}\ \mathfrak c\,(1+\ell^2) .
\end{align*}

\step By definition, $n_E=\mathcal K+1$.

\step For $0\le n\le\mathcal K$ we have $\tau_n\le\sigma_E$, and therefore
$\kappa_1(Y(\tau_n))\overset{\eqref{d:eq:count}}{\le}\widehat\kappa(\tau_n)
\le\ell+\lambda\tau_n+\mathcal V\le G$.

\step $\mathcal K\le K^\ast(\sigma_E)
\overset{\eqref{d:eq:count}}{\le}\widehat\kappa(\sigma_E)\le G$.

\step The first bracket is \eqref{d:eq:endpoint}. The second uses
$(a+b+c)^2\le3(a^2+b^2+c^2)$ and $\E_y(\mathcal V^2)\le2\kappa_*^2$. The third
uses \eqref{d:eq:sigbound} and $\E_y(\mathcal V)\le\kappa_*$.
\end{proof}
Step~IV is the proof of Theorem~\ref{d:thm:freg}.
\begin{proof}[Proof of Theorem~\ref{d:thm:freg}]
Put $\nu_0:=0$ and, recursively, $\nu_{j+1}:=\min\bigl\{n>\nu_j:\ \tau_n\ge
  \inf\{t\ge\tau_{\nu_j}:Y(t)\in E\}\bigr\},
  \mathcal Q:=\min\{j\ge1:Y(\tau_{\nu_j})\in C\},$
so that $\nu_{j+1}-\nu_j$ is the index $n_E$ of the process
$(Y(\tau_{\nu_j}+u))_{u\ge0}$. We show
\begin{align*}
  \E_y\Bigl(\sum_{n<n_C}\bigl(1+\kappa_1(Y(\tau_n))\bigr)\Bigr)
  &\ \overset{\textup{(i)}}{\le}\ \sum_{j\ge0}\E_y\Bigl(\mathbf 1_{\{\mathcal Q>j\}}
    \sum_{n=\nu_j}^{\nu_{j+1}-1}\bigl(1+\kappa_1(Y(\tau_n))\bigr)\Bigr)\\
  &\ \overset{\textup{(ii)}}{\le}\ \mathfrak c\sum_{j\ge0}\E_y\Bigl(\mathbf 1_{\{\mathcal Q>j\}}\,
    \bigl(1+\kappa_1(Y(\tau_{\nu_j}))^2\bigr)\Bigr)\\
  &\ \overset{\textup{(iii)}}{\le}\ \mathfrak c\,\bigl(1+\kappa_1(y)^2\bigr)
    +\mathfrak c\sum_{j\ge1}\E_y\Bigl(\mathbf 1_{\{\mathcal Q>j-1\}}\,
    \bigl(1+\kappa_1(Y(\tau_{\nu_j}))^2\bigr)\Bigr)\\
  &\ \overset{\textup{(iv)}}{\le}\ \mathfrak c\,\bigl(1+\kappa_1(y)^2\bigr)
    +\mathfrak c\,(1+Q_2)\sum_{j\ge1}\Pp_y(\mathcal Q>j-1)\\
  &\ \overset{\textup{(v)}}{\le}\ \mathfrak c\,\bigl(1+\kappa_1(y)^2\bigr)
    +\mathfrak c\sum_{j\ge1}2^{-(j-1)}
  \ \le\ \mathfrak c\,\bigl(1+\kappa_1(y)^2\bigr) .
\end{align*}

\firststep By \textup{(v)}, $\mathcal Q<\infty$ almost surely. Since
$Y(\tau_{\nu_{\mathcal Q}})\in C$ and $\nu_{\mathcal Q}\ge1$, we have
$n_C\le\nu_{\mathcal Q}$, so every index $n<n_C$ lies in an interval
$[\nu_j,\nu_{j+1})$ with $j<\mathcal Q$, and the summands are non-negative.

\step By Lemma~\ref{lem:renewal} the process $(Y(\tau_{\nu_j}+u))_{u\ge0}$
has, given $\mathcal F_{\tau_{\nu_j}}$, the law $\Pp_{Y(\tau_{\nu_j})}$. Since
$\{\mathcal Q>j\}\in\mathcal F_{\tau_{\nu_j}}$, Proposition~\ref{d:prop:sum}
gives
\[
  \E\Bigl(\sum_{n=\nu_j}^{\nu_{j+1}-1}\bigl(1+\kappa_1(Y(\tau_n))\bigr)\Bigm|\mathcal F_{\tau_{\nu_j}}\Bigr)
  \ \le\ \mathfrak c\,\bigl(1+\kappa_1(Y(\tau_{\nu_j}))^2\bigr) .
\]

\step For $j=0$ we have $\mathcal Q>0$ and $Y(\tau_{\nu_0})=y$. For $j\ge1$,
$\{\mathcal Q>j\}\subseteq\{\mathcal Q>j-1\}$.

\step By Lemma~\ref{lem:renewal} at $\tau_{\nu_{j-1}}$ and
Theorem~\ref{d:prop:endpoint}, for $j\ge1$,
\[
  \E\bigl(\kappa_1(Y(\tau_{\nu_{j}}))\mid\mathcal F_{\tau_{\nu_{j-1}}}\bigr)\le R_1,
  \qquad
  \E\bigl(\kappa_1(Y(\tau_{\nu_{j}}))^2\mid\mathcal F_{\tau_{\nu_{j-1}}}\bigr)\le Q_2,
\]
and $\{\mathcal Q>j-1\}\in\mathcal F_{\tau_{\nu_{j-1}}}$.

\step By \textup{(iv)} and Markov's inequality, for $j\ge0$,
\[
  \Pp\bigl(Y(\tau_{\nu_{j+1}})\notin C\ \big|\ \mathcal F_{\tau_{\nu_j}}\bigr)
  \ \le\ \frac{\E(\kappa_1(Y(\tau_{\nu_{j+1}}))\mid\mathcal F_{\tau_{\nu_j}})}{2R_1}
  \ \le\ \frac12 ,
\]
and hence $\Pp_y(\mathcal Q>j)\le2^{-j}$ by induction on $j$.
\end{proof}

\begin{proof}[Proof of Theorem~\ref{res:B}]
Every summand in Theorem~\ref{d:thm:freg} is at least $1$, so $n_C<\infty$
almost surely for every $y\in\mathcal S$. For $y\in C$ the bound of
Theorem~\ref{d:thm:freg} is at most $\mathfrak c\,(1+4R_1^2)$.
\end{proof}

\section{Proof of Theorem~\ref{res:C}}
\label{sec:minorisation}

Step~1 shows that for every initial state in $E$ the law of the state after
the first click is bounded from below by a fixed measure. Step~2 shows that
from every initial state in $C$ the process $Y$ enters $E$ before $n_*$
clicks have occurred with probability at least $\frac12$, and combines this
with Step~1.

Let $t_{y_E}$, $c_{y_E}$ and $\zeta_{y_E}$ be the constants
and the measure of Theorem~\ref{mpv:b} for $b=y_E$. Every $z\in E$ satisfies
$z_0\ge y_E$, so
$\Pp_z\bigl(X(t_{y_E})\in B,\ \tau_1>t_{y_E}\bigr)\ge c_{y_E}\,\zeta_{y_E}(B)$ for every
$z\in E$ and every Borel set $B\subseteq\mathcal S$. Let $\mathcal K$
and $d_0$ be as in Section~\ref{sec:return}. Put
\[
  n_*:=\bigl\lceil2\bigl(\tfrac83R_1+d_0\bigr)\bigr\rceil+1,\qquad
  \epsilon_*:=\tfrac{c_{y_E}}2,\qquad
  \varphi_*(A):=\int_{\mathcal S}\zeta_{y_E}(dw)\,\Pp_w(Y(\tau_1)\in A)
\]
for Borel $A\subseteq\mathcal S$.

\pstep{Step 1: a lower bound for initial states in $E$}
For every $w\in E$,
\begin{equation}\label{eq:fromE}
  \Pp_w(Y(\tau_1)\in A)
  \ \overset{\textup{(i)}}{\ge}\ \E_w\bigl(\mathbf 1_{\{\tau_1>t_{y_E}\}}\Pp_{X(t_{y_E})}(Y(\tau_1)\in A)\bigr)
  \ \overset{\textup{(ii)}}{\ge}\ c_{y_E}\,\varphi_*(A) .
\end{equation}

\firststep Since $w\in\mathcal S$, we have $K^\ast(0)=0$, so $Y=X$ before the
first click. On $\{\tau_1>t_{y_E}\}$ the state $Y(\tau_1)$ is the state after the
first click of the process $(Y(t_{y_E}+u))_{u\ge0}$, and the inequality follows
from Lemma~\ref{lem:renewal} at the time $t_{y_E}$.

\step The function $v\mapsto\Pp_v(Y(\tau_1)\in A)$ on $\mathcal S$ is
non-negative and measurable (Theorem~\ref{wp:thm:markov}), and the bound of
Theorem~\ref{mpv:b} extends from indicator functions to such functions.

\pstep{Step 2: the lower bound of Theorem~\ref{res:C} for initial states in $C$}Let $y\in C$ and let $M:=\max\{n\ge0:\tau_n\le\sigma_E\}$ be the number of
clicks up to the time $\sigma_E$, which is finite almost surely by
\eqref{d:eq:sigbound}. We show
\begin{align*}
  \sum_{k=1}^{n_*}\Pp_y(Y(\tau_k)\in A)
  &\ \overset{\textup{(i)}}{\ge}\ \Pp_y\bigl(M<n_*,\ Y(\tau_{M+1})\in A\bigr)
  \ \overset{\textup{(ii)}}{=}\ \E_y\bigl(\mathbf 1_{\{M<n_*\}}\Pp_{Y(\sigma_E)}(Y(\tau_1)\in A)\bigr)\\
  &\ \overset{\textup{(iii)}}{\ge}\ c_{y_E}\,\varphi_*(A)\,\Pp_y(M<n_*)
  \ \overset{\textup{(iv)}}{\ge}\ \epsilon_*\,\varphi_*(A) .
\end{align*}

\firststep The events $\{M=k-1,\ Y(\tau_k)\in A\}$, $1\le k\le n_*$, are
disjoint, and their union is the event on the right-hand side.

\step By Lemma~\ref{lem:renewal} at $\sigma_E$, the first click time of the
process $(Y(\sigma_E+u))_{u\ge0}$ is $\tau_{M+1}-\sigma_E$, so $Y(\tau_{M+1})$ is
its state after the first click, and $\{M<n_*\}\in\mathcal F_{\sigma_E}$.

\step $Y(\sigma_E)\in E$ by Theorem~\ref{mpv:inE}, and \eqref{eq:fromE}.

\step At most one click occurs at the time $\sigma_E$, so
$M\le\mathcal K+1$. By Markov's inequality, \eqref{d:eq:Kbound} and
$\kappa_1(y)\le2R_1$,
\[
  \Pp_y(M\ge n_*)\ \le\ \Pp_y(\mathcal K\ge n_*-1)
  \ \le\ \frac{\frac43\kappa_1(y)+d_0}{n_*-1}
  \ \le\ \frac{\frac83R_1+d_0}{n_*-1}\ \le\ \frac12 .
\]

\pstep{Step 3: $\varphi_*$ is a probability measure on $\mathcal S$}
This holds because $\zeta_{y_E}$ is a probability measure on $\mathcal S$ and
$\Pp_w(Y(\tau_1)\in\mathcal S)=\Pp_w(\tau_1<\infty)=1$ for every
$w\in\mathcal S$ by Proposition~\ref{prop:A2}.

\section{The stationary distribution of \texorpdfstring{$Y$}{Y}}\label{sec:erg}
This section proves Theorem~\ref{i:thm:stat}. The statements of this section are formulated for
initial states $y\in\mathcal S$. For $x\in\mathbb S^\circ$ and
$k:=K^\ast(0)$ we have $x=\mathfrak s^ky$ with $y\in\mathcal S$ and
$\kappa_1(y)\le\kappa_1(x)$, and the law of $Y$ under $\Pp_x$ is the law of
$Y$ under $\Pp_y$ (Step~2 of the proof of Theorem~\ref{i:thm:main}). Hence
they hold for $x\in\mathbb S^\circ$ as well.

We use the following notation. Let $(P_t)_{t\ge0}$ be the transition
function of $Y$ (Lemma~\ref{lem:Ymarkov}). For a measure $\mu$ on $\mathcal S$ let $\mu P_t:=\int\mu(dy)\,P_t(y,\cdot)$,
and for a bounded measurable $f:\mathcal S\to\RR$ let
$P_tf(y):=\E_y\bigl(f(Y(t))\bigr)$. The total variation distance of two
probability measures $\mu$ and $\mu'$ on $\mathcal S$ is
$\|\mu-\mu'\|:=\sup_B|\mu(B)-\mu'(B)|$, where the supremum is over all Borel
sets $B\subseteq\mathcal S$.

\subsection{Proof of Theorem~\ref{i:stat:e}}

As in Step~2 of the proof of Theorem~\ref{i:thm:main} it suffices to consider
$x\in\mathcal S$. By \eqref{eq:hatcount} and Lemma~\ref{lem:runmax},
$K^\ast(t)\le\widehat\kappa(t)\le\kappa_1(x)+\lambda t+\mathcal V$, so
$0\le K^\ast(t)/t\le\kappa_1(x)+\lambda+\mathcal V$ for $t\ge1$, and
$\mathcal V$ has moments of all orders by \eqref{d:eq:runmax}. The claim
follows from Theorem~\ref{i:thm:main} and dominated convergence.

\subsection{Proof of Theorem~\ref{i:stat:b}}
Let $\widetilde\nu$ and $\overline T$ be as in the proof of
Theorem~\ref{i:thm:main}. The measure $\pi$ of Theorem~\ref{i:thm:stat} is
\[
  \pi(B):=\frac1{\overline T}\int_{\mathcal S}
  \E_y\Bigl(\int_0^{\tau_1}\mathbf 1_B(Y(s))\,ds\Bigr)\,\widetilde\nu(dy),
  \qquad B\subseteq\mathcal S\text{ Borel}.
\]
We prove more than Theorem~\ref{i:stat:b}, because the proof of
Theorem~\ref{i:stat:d} needs the unbounded function $\kappa_2$. We show that
$\pi$ is a probability measure on $\mathcal S$ and that, for every
$y\in\mathcal S$ and every measurable $f:\mathcal S\to\RR$ with
$\int|f|\,d\pi<\infty$,
\begin{equation}\label{erg:eq:ergodic}
  \frac1t\int_0^tf(Y(s))\,ds\ \conv{t\to\infty}{\Pp_y\text{-a.s.}}\ \int f\,d\pi ,
\end{equation}
and that \eqref{erg:eq:ergodic} also holds for every measurable $f\ge0$ with
$\int f\,d\pi=\infty$.
\begin{proof}
\pstep{Step 1: $\pi$ is a probability measure}
Each coordinate $Y_k(t)=X_{K^\ast(t)+k}(t)$ is right-continuous in $t$,
because every $X_j$ is continuous and $K^\ast$ is right-continuous
(Lemma~\ref{lem:clicks}\textup{(a)}). Hence $(s,\omega)\mapsto Y(s,\omega)$ is
jointly measurable, and the integrals over $s$ are measurable by Fubini's
theorem. By Step~1 of the proof of Theorem~\ref{i:thm:main},
$0<\overline T<\infty$. The set
function $\pi$ is a
measure by monotone convergence, and $\pi(\mathcal S)=\overline T/\overline T=1$.
By monotone convergence again, for every measurable $f\ge0$,
\begin{equation}\label{erg:eq:pif}
  \int f\,d\pi\ =\ \frac1{\overline T}\int_{\mathcal S}
  \E_y\Bigl(\int_0^{\tau_1}f(Y(s))\,ds\Bigr)\,\widetilde\nu(dy) .
\end{equation}

\pstep{Step 2: the law of large numbers along the clicks}
Let $f\ge0$ with $\int f\,d\pi<\infty$, put $f:=0$ on
$\mathbb S\setminus\mathcal S$, and let
$G_n:=\bigl(S_n,\int_0^{S_n}f(\xi_n(u))\,du\bigr)$ with values in
$[0,\infty)\times[0,\infty]$. This is a measurable function of $(S_n,\xi_n)$ by
Fubini's theorem. By Lemma~\ref{lem:extended} and
Proposition~\ref{prop:concl}, $W_n=(Y(\tau_n),G_{n-1})$ is a positive Harris
recurrent Markov chain with invariant probability measure $\overline\nu$, and
\[
  \int a\,\overline\nu(dy,ds,da)
  \ \overset{\eqref{eq:extint}}{=}\ \int_{\mathcal S}\E_y\Bigl(\int_0^{\tau_1}f(Y(s))\,ds\Bigr)\widetilde\nu(dy)
  \ \overset{\eqref{erg:eq:pif}}{=}\ \overline T\int f\,d\pi\ <\ \infty .
\]
Since $\int_0^{S_{k-1}}f(\xi_{k-1}(u))\,du=\int_{\tau_{k-1}}^{\tau_k}f(Y(s))\,ds$,
Theorem~\ref{mt:thm:lln} gives, from every initial state,
\[
  \frac1n\int_0^{\tau_n}f(Y(s))\,ds
  \ =\ \frac1n\sum_{k=1}^n\int_{\tau_{k-1}}^{\tau_k}f(Y(s))\,ds
  \ \conv{n\to\infty}{\text{a.s.}}\ \overline T\int f\,d\pi .
\]

\pstep{Step 3: from the number of clicks to time}
Let $n(t):=\max\{n:\tau_n\le t\}$. By Step~5 of the proof of
Theorem~\ref{i:thm:main}, $n(t)/t\to1/\overline T$ almost surely. Since $f\ge0$ and
$\tau_{n(t)}\le t<\tau_{n(t)+1}$,
\[
  \frac{n(t)}t\cdot\frac1{n(t)}\int_0^{\tau_{n(t)}}f(Y(s))\,ds
  \ \le\ \frac1t\int_0^tf(Y(s))\,ds
  \ \le\ \frac{n(t)+1}t\cdot\frac1{n(t)+1}\int_0^{\tau_{n(t)+1}}f(Y(s))\,ds ,
\]
and by Step~2 both bounds converge almost surely to
$\frac1{\overline T}\cdot\overline T\int f\,d\pi=\int f\,d\pi$.

\pstep{Step 4: general $f$}
Let $\int|f|\,d\pi<\infty$. Steps~2 and~3 apply to $f^+$ and to
$(-f)^+$, and $f=f^+-(-f)^+$. Let now $f\ge0$ and $\int f\,d\pi=\infty$. For
every $j\in\NN$, Steps~2 and~3 apply to the bounded function $f\wedge j$, so
almost surely
\[
  \liminf_{t\to\infty}\frac1t\int_0^tf(Y(s))\,ds
  \ \ge\ \lim_{t\to\infty}\frac1t\int_0^t(f\wedge j)(Y(s))\,ds
  \ =\ \int(f\wedge j)\,d\pi ,
\]
and the right-hand side tends to $\infty$ for $j\to\infty$ by monotone
convergence.
\end{proof}

\subsection{Proof of Theorem~\ref{i:stat:a}}

Let $f:\mathcal S\to\RR$ be bounded and measurable. By
\eqref{erg:eq:ergodic}, dominated convergence and Fubini's theorem,
\begin{equation}\label{erg:eq:cesaro}
  \frac1t\int_0^tP_sf(y)\,ds\ \conv{t\to\infty}{}\ \int f\,d\pi
  \qquad\text{for every }y\in\mathcal S .
\end{equation}

\pstep{Step 1: $\pi P_u=\pi$}
Let $u\ge0$ and $y\in\mathcal S$. By
\eqref{erg:eq:cesaro} for the bounded function $P_uf$ and by
\eqref{erg:eq:markov},
\[
  \int P_uf\,d\pi
  \ =\ \lim_{t\to\infty}\frac1t\int_0^tP_{s+u}f(y)\,ds
  \ =\ \int f\,d\pi ,
\]
because the integrals of $P_sf(y)$ over $[u,t+u]$ and over $[0,t]$ differ
by at most $2u\sup|f|$.

\pstep{Step 2: uniqueness}
Let $\pi'$ be a probability measure on $\mathcal S$ with $\pi'P_s=\pi'$ for
every $s\ge0$. Then
$\int f\,d\pi'=\int\pi'(dy)\,\frac1t\int_0^tP_sf(y)\,ds \xrightarrow[]{t \to \infty} \int f\,d\pi$. Hence $\pi'=\pi$.

\subsection{Proof of Theorem~\ref{i:stat:d}}
By Theorem~\ref{wp:sde} the mean number of mutations $\kappa_1(X)$ increases
at rate $\lambda$ by mutation and decreases at rate $\alpha\kappa_2(X)$ by
selection. The convergence \eqref{erg:eq:ergodic} of the time averages turns
this into the formula for $\gamma$.
\begin{proof}
Let $y\in\mathcal S$. All statements hold $\Pp_y$-almost surely. Let
$A(t):=\frac1N\int_0^t\kappa_2(Y(s))\,ds$.

\pstep{Step 1: an identity for $K^\ast$}
Shifting all labels does not change the variance, so
$\kappa_2(X(s))=\kappa_2(Y(s))$. With the local martingale $M_1$ of
Theorem~\ref{wp:sde}, whose quadratic variation is $A$, and by Theorem~\ref{wp:sde}
\begin{equation}\label{erg:eq:Kid}
  K^\ast(t)\ \overset{\eqref{eq:decomp}}{=}\ \kappa_1(X(t))-\kappa_1(Y(t))
  \ {=}\ \kappa_1(y)+\lambda t-\alpha NA(t)+M_1(t)-\kappa_1(Y(t)) .
\end{equation}

\pstep{Step 2: a bound for $M_1$}
Let $\theta>0$ and $\varepsilon\in\{-1,1\}$. The process
$\exp\bigl(\varepsilon\theta M_1(t)-\frac{\theta^2}2A(t)\bigr)$ is a
non-negative local martingale with initial value $1$, hence a
supermartingale, and for every $a>0$
\[
  \Pp_y\Bigl(\sup_{t\ge0}\bigl(\varepsilon M_1(t)-\tfrac\theta2A(t)\bigr)\ge a\Bigr)
  \ =\ \Pp_y\Bigl(\sup_{t\ge0}\exp\bigl(\varepsilon\theta M_1(t)-\tfrac{\theta^2}2A(t)\bigr)\ge e^{\theta a}\Bigr)
  \ \le\ e^{-\theta a} .
\]
Hence $\mathcal V_\theta:=\sup_{t\ge0}\bigl(|M_1(t)|-\frac\theta2A(t)\bigr)<\infty$,
that is,
\begin{equation}\label{erg:eq:Mbound}
  |M_1(t)|\ \le\ \tfrac\theta2A(t)+\mathcal V_\theta\qquad\text{for all }t\ge0 .
\end{equation}

\pstep{Step 3: $\kappa_1(Y(t))/t\to0$}
Let $G_n:=\sup_{u<S_n}\kappa_1(\xi_n(u))$ be the supremum of $\kappa_1(Y)$
over the $n$-th cycle. Since $\kappa_1(Y(t))=\kappa_1(X(t))-K^\ast(t)$ is
right-continuous, the supremum can be taken over rational $u$, so $G_n$ is a
measurable function of $(S_n,\xi_n)$. By Lemma~\ref{lem:extended} and Proposition~\ref{prop:concl},
$W_n=(Y(\tau_n),G_{n-1})$ is a positive Harris recurrent Markov chain with
invariant probability measure $\overline\nu$, and
\[
  \int g\,\overline\nu(dy,dg)
  \ \overset{\eqref{eq:extint}}{=}\ \int_{\mathcal S}\E_y\Bigl(\sup_{s<\tau_1}\kappa_1(Y(s))\Bigr)\widetilde\nu(dy)
  \ \overset{\eqref{eq:supint}}{<}\ \infty .
\]
By Theorem~\ref{mt:thm:lln}, $\frac1n\sum_{k=1}^nG_{k-1}$ converges to a
finite limit, which implies $G_n/n\to0$. With
$n(t)=\max\{n:\tau_n\le t\}$ we have $\kappa_1(Y(t))\le G_{n(t)}$, and
$n(t)/t\to1/\overline T$ by Step~3 of the proof of
Theorem~\ref{i:stat:b}. Hence $\kappa_1(Y(t))/t\to0$.

\pstep{Step 4: $\int\kappa_2\,d\pi<\infty$}
Assume $\int\kappa_2\,d\pi=\infty$. Then $A(t)/t\to\infty$ by
\eqref{erg:eq:ergodic}, and
\[
  0\ \le\ \frac{K^\ast(t)}t
  \ \overset{\textup{(i)}}{\le}\ \frac{\kappa_1(y)}t+\lambda-\alpha N\frac{A(t)}t+\frac{M_1(t)}t
  \ \overset{\textup{(ii)}}{\le}\ \lambda-\frac{\alpha N}2\cdot\frac{A(t)}t+\frac{\kappa_1(y)+\mathcal V_{\alpha N}}t
  \ \conv{t\to\infty}{}\ -\infty .
\]
Here \textup{(i)} is \eqref{erg:eq:Kid} with $\kappa_1(Y(t))\ge0$, and
\textup{(ii)} is \eqref{erg:eq:Mbound} with $\theta=\alpha N$. This is a
contradiction.

\pstep{Step 5: the formula}
By Step~4 and \eqref{erg:eq:ergodic},
$A(t)/t\to\frac1N\int\kappa_2\,d\pi<\infty$. By \eqref{erg:eq:Mbound}, for
every $\theta>0$,
\[
  \limsup_{t\to\infty}\frac{|M_1(t)|}t
  \ \le\ \limsup_{t\to\infty}\Bigl(\frac\theta2\cdot\frac{A(t)}t+\frac{\mathcal V_\theta}t\Bigr)
  \ =\ \frac\theta{2N}\int\kappa_2\,d\pi ,
\]
and letting $\theta\to0$ along a sequence gives $M_1(t)/t\to0$. We divide
\eqref{erg:eq:Kid} by $t$ and let $t\to\infty$. The left-hand side tends to
$\gamma$ by Theorem~\ref{i:thm:main}, and the right-hand side tends to
$\lambda-\alpha\int\kappa_2\,d\pi$ by Step~3.

\pstep{Step 6: $\int\kappa_2\,d\pi>0$}
A state $z\in\mathcal S$ with $z_0<1$ has individuals with different numbers
of mutations, so $\kappa_2(z)>0$. It therefore suffices to show
$\pi(\{z:z_0<1\})>0$. Let $y\in\mathcal S$. The time $\tau_1$ is finite, $X_0$
is continuous, and $X_0(\tau_1)=0$. Hence $Y_0(s)=X_0(s)<1$ for all $s$ in an
interval of positive length that ends at $\tau_1$, and
$\E_y\bigl(\int_0^{\tau_1}\mathbf 1_{\{Y_0(s)<1\}}\,ds\bigr)>0$. This holds for
every $y\in\mathcal S$, and the definition of $\pi$ gives
$\pi(\{z:z_0<1\})>0$.
\end{proof}
\begin{remark}[Comparison with the Poisson distribution]
The Poisson distribution with mean $\frac\lambda\alpha$ is a stationary
state of the system \eqref{eq:DS} without noise, as one checks by inserting
it into the drift of \eqref{eq:DS}. It corresponds to the profile of
\citet{Haigh1978}. Its variance is $\frac\lambda\alpha$, for which the drift
$\lambda-\alpha\kappa_2$ of the mean number of mutations vanishes. By Theorem~\ref{i:stat:d},
\[
  0\ <\ \int\kappa_2\,d\pi\ =\ \frac{\lambda-\gamma}\alpha\ <\ \frac\lambda\alpha .
\]
Under $\pi$ the mean variance of the number of mutations is therefore
smaller than the variance of this Poisson distribution, and the rate
$\gamma$ is $\alpha$ times the difference.
\end{remark}

\subsection{Exponential convergence of the law of \texorpdfstring{$Y(t)$}{Y(t)}}
This subsection
proves that the law of $Y(t)$ itself converges to $\pi$ in total variation
at an exponential rate (Theorem~\ref{i:stat:c}). The proof applies the
geometric ergodic theorem for Markov chains (Theorem~\ref{mt:thm:geo}) to the
chain $(Y(nh))_{n\ge0}$ for a suitable $h>0$. This needs two properties. First, the chain
must be aperiodic. Theorem~\ref{mpv:b} bounds the law
of the state at the single time $t_b$ from below, which alone would allow
that the law of $Y(t)$ depends periodically on $t$. We therefore extend the
estimate to all times in an interval $[t_b,t_b+\delta_b]$ with the same
measure on the right-hand side (Lemma~\ref{erg:lem:chain}). The extension
uses Lemma~\ref{erg:lem:stay}, which states that a large fittest class
remains large for a short time, uniformly in the rest of the state. Second,
the time at which the chain enters a petite set must have an exponential
moment. We first bound an exponential moment of the time $\sigma_E$ at which
$Y$ enters $E$ (Lemma~\ref{erg:lem:sigE}) and then pass from $\sigma_E$ to a
multiple of $h$ (Lemma~\ref{erg:lem:return}).
\begin{lemma}\label{erg:lem:stay}
Let $b\in(0,\frac12]$ and
$\delta_b:=\min\bigl\{\frac{\ln(3/2)}\lambda,\frac{2Nb^2}9\bigr\}$. Then, for
every $z\in\mathcal S$ with $z_0\ge2b$,
\[
  \Pp_z\bigl(X_0(s)\ge b\text{ for all }s\in[0,\delta_b]\bigr)\ \ge\ \tfrac12 .
\]
\end{lemma}
\begin{proof}
By Theorem~\ref{wp:sde},
\[
  X_0(t)\ =\ z_0+\int_0^t\bigl(\alpha\kappa_1(X(s))-\lambda\bigr)X_0(s)\,ds+M_0(t) ,
\]
where $M_0$ is a continuous local martingale with quadratic variation
$\frac1N\int_0^tX_0(s)(1-X_0(s))\,ds\le\frac t{4N}$. Let
$L(t):=\int_0^te^{\lambda s}\,dM_0(s)$. Its quadratic variation at time $\delta_b$
is at most $\frac{e^{2\lambda\delta_b}\delta_b}{4N}$, so $L$ is a square-integrable
martingale on $[0,\delta_b]$. By the product rule,
\[
  e^{\lambda t}X_0(t)\ =\ z_0+\alpha\int_0^te^{\lambda s}\kappa_1(X(s))X_0(s)\,ds+L(t)
  \ \ge\ z_0+L(t) .
\]
Moreover, by Doob's inequality and It\^o isometry, 
\[
  \Pp_z\Bigl(\sup_{s\le\delta_b}|L(s)|\ge\frac b2\Bigr)
  {\le}\ \frac{4\,\E_z\bigl(L(\delta_b)^2\bigr)}{b^2}
  {\le}\ \frac{e^{2\lambda\delta_b}\delta_b}{Nb^2}
  {\le}\ \frac{9\delta_b}{4Nb^2}
 {\le}\ \frac12 .
\]

\noindent On the event $\{\sup_{s\le\delta_b}|L(s)|<\frac b2\}$ we have, for
every $s\le\delta_b$,
$X_0(s)\ge e^{-\lambda s}\bigl(z_0-\frac b2\bigr)\ge\frac23\cdot\frac{3b}2=b$.
\end{proof}
We now fix the constants that are used in the rest of this subsection. Let
$b\in(0,\frac14]$ with $4b\le y_E$ be such that the set
$F:=\{z\in\mathcal S:z_0\ge2b\}$ satisfies $\pi(F)>0$. Such a $b$ exists
because $\pi(\mathcal S)=1$ and $z_0>0$ for every $z\in\mathcal S$. Let
$\delta_b$ be as in Lemma~\ref{erg:lem:stay}, let $h:=\frac{\delta_b}2$,
and let $t_b$, $c_b$ and $\zeta_b$ be as in Theorem~\ref{mpv:b}. 

\begin{lemma}\label{erg:lem:chain}
\begin{enumerate}[label=\textup{(\alph*)},ref=\thelemma\textup{(\alph*)},leftmargin=*,itemsep=2pt]
\item For all $z\in F$, all $s\in[t_b,t_b+\delta_b]$ and all Borel sets
  $B\subseteq\mathcal S$,
  \begin{equation}\label{erg:eq:interval}
    P_s(z,B)\ \ge\ \tfrac{c_b}2\,\zeta_b(B) .
  \end{equation}
\item The chain $(Y(nh))_{n\ge0}$ is $\zeta_b$-irreducible and aperiodic, and $\pi$ is equivalent to its
  maximal irreducibility measure $\psi$.
\item The set $F$ is petite for the chain $(Y(nh))_{n\ge0}$.
\end{enumerate}
\end{lemma}
\begin{proof}
\begin{itemize}[leftmargin=0pt,itemindent=2.2em,labelsep=.5em,itemsep=4pt]
\item[\textup{(a)}] Let $r:=s-t_b\in[0,\delta_b]$ and $A_r:=\{X_0(u)\ge b\text{ for all }u\le r\}$.
Then
\begin{align*}
  P_s(z,B)
  &\ \overset{\textup{(i)}}{\ge}\ \E_z\bigl(\mathbf 1_{A_r}\,\Pp_{Y(r)}(Y(t_b)\in B)\bigr)
  \ \overset{\textup{(ii)}}{\ge}\ \E_z\bigl(\mathbf 1_{A_r}\,\Pp_{Y(r)}(X(t_b)\in B,\ \tau_1>t_b)\bigr)\\
  &\ \overset{\textup{(iii)}}{\ge}\ c_b\,\zeta_b(B)\,\Pp_z(A_r)
  \ \overset{\textup{(iv)}}{\ge}\ \tfrac{c_b}2\,\zeta_b(B) .
\end{align*}

\firststep By Lemma~\ref{lem:renewal} at the deterministic time $r$, and
$A_r\in\mathcal F_r$.

\step For $w\in\mathcal S$ we have $K^\ast(t)=0$ for $t<\tau_1$ under
$\Pp_w$, so $Y(t_b)=X(t_b)$ on $\{\tau_1>t_b\}$.

\step On $A_r$ no click occurs up to time $r$, so $Y(r)=X(r)$ and
$Y_0(r)\ge b$. Theorem~\ref{mpv:b} applies to the initial state $Y(r)$.

\step $A_r\supseteq A_{\delta_b}$, and $\Pp_z(A_{\delta_b})\ge\frac12$ by
Lemma~\ref{erg:lem:stay}.
\item[\textup{(b)}] \emph{Irreducibility.} Let $y\in\mathcal S$ and $\zeta_b(B)>0$. By
\eqref{erg:eq:cesaro} with $f=\mathbf 1_F$,
$\frac1t\int_0^tP_r(y,F)\,dr\to\pi(F)>0$, so there is $r\ge0$ with
$P_r(y,F)>0$. Let $n:=\lceil\frac{r+t_b}h\rceil\ge1$. Then
$nh-r\in[t_b,t_b+\delta_b]$, and
\[
  P_{nh}(y,B)\ \overset{\eqref{erg:eq:markov}}{\ge}\ \int_FP_r(y,dz)\,P_{nh-r}(z,B)
  \ \overset{\eqref{erg:eq:interval}}{\ge}\ P_r(y,F)\,\tfrac{c_b}2\,\zeta_b(B)\ >\ 0 .
\]

\emph{Invariant measure.} By Theorem~\ref{i:stat:a}, $\pi P_h=\pi$, and
$\pi$ is equivalent to $\psi$ by Theorem~\ref{mt:thm:pos}.

\emph{Aperiodicity.} Let $D_1,\dots,D_d$ be a $d$-cycle and
$D_\ast:=\mathcal S\setminus\bigcup_iD_i$, so that $\psi(D_\ast)=0$. The indices of the
sets $D_i$ are taken modulo $d$. We show $d=1$. Since $\zeta_b$ is absolutely continuous with respect to $\psi$
(Theorem~\ref{mt:prop:psi}), there is $i$ with $\zeta_b(D_i)>0$. Since
$\pi(D_\ast)=0<\pi(F)$, there are $j$ and $z\in F\cap D_j$. Let
$n_0:=\lceil\frac{t_b}h\rceil$, so that $n_0h$ and $(n_0+1)h$ lie in
$[t_b,t_b+\delta_b]$. For $k\in\{n_0,n_0+1\}$,
\[
  P_{kh}(z,D_i)\ \overset{\eqref{erg:eq:interval}}{\ge}\ \tfrac{c_b}2\,\zeta_b(D_i)\ >\ 0
  \qquad\text{and}\qquad
  P_{kh}(z,D_{j+k})\ =\ 1 .
\]
The sets $D_1,\dots,D_d$ are disjoint, so $D_i=D_{j+k}$ for both values of
$k$. Hence $d$ divides $(j+n_0+1)-(j+n_0)=1$.
\item[\textup{(c)}] Let $n_0:=\lceil\frac{t_b}h\rceil$. By
\eqref{erg:eq:interval}, $P_{n_0h}(z,\cdot)\ge\frac{c_b}2\zeta_b$ for every
$z\in F$, so $F$ is petite.
\end{itemize}
\end{proof}
In Lemmas~\ref{erg:lem:sigE} and~\ref{erg:lem:return}, $\mathcal K$ and $\zeta_k$ are as in Section~\ref{sec:return}.
\begin{lemma}[An exponential moment of $\sigma_E$]\label{erg:lem:sigE}
Let $\eta_1:=\frac{4\lambda}7\min\{1,\frac{\alpha N}8\}$. Then
$\E_y\bigl(e^{\eta_1\sigma_E}\bigr)\le6\,e^{\alpha N\kappa_1(y)}$ for every
$y\in\mathcal S$.
\end{lemma}
\begin{proof}
Let $y\in\mathcal S$, $\ell:=\kappa_1(y)$ and
$\vartheta:=\min\{1,\frac{\alpha N}8\}$, so that
$\eta_1\cdot\frac7{8\lambda}=\frac\vartheta2$.

\pstep{Step 1: the exponential moment}
We show
\begin{align*}
  \E_y\bigl(e^{\eta_1\sigma_E}\bigr)
  & {=}\ 1+\int_0^\infty\eta_1e^{\eta_1s}\,\Pp_y(\sigma_E>s)\,ds
  \ \overset{\textup{(i)}}{\le}\ 1+3\,e^{\alpha N\ell}\sum_{n\ge0}e^{-\vartheta n}\bigl(e^{\vartheta(n+1)/2}-e^{\vartheta n/2}\bigr)\\
  &\ =\ 1+3\,e^{\alpha N\ell}\,\frac{e^{\vartheta/2}-1}{1-e^{-\vartheta/2}}
  \ =\ 1+3\,e^{\alpha N\ell}\,e^{\vartheta/2}
  \ \overset{\textup{(ii)}}{\le}\ 6\,e^{\alpha N\ell} .
\end{align*}

\firststep For $s$ in the interval
$\bigl[\frac{7n}{8\lambda},\frac{7(n+1)}{8\lambda}\bigr]$ we have
$\Pp_y(\sigma_E>s)\le\Pp_y\bigl(\sigma_E>\frac{7n}{8\lambda}\bigr)\le3\,e^{\alpha N\ell}e^{-\vartheta n}$
by \eqref{erg:eq:sigtail}, which is proved in Step~2, and the integral of
$\eta_1e^{\eta_1s}$ over this interval is
$e^{\vartheta(n+1)/2}-e^{\vartheta n/2}$.

\step $\vartheta\le1$ and $1+3\sqrt e\le6$.

\pstep{Step 2: the tail of $\sigma_E$}
Let $n\in\Nz$. We show
\begin{align}
  \Pp_y\Bigl(\sigma_E>\frac{7n}{8\lambda}\Bigr)
  &\ \overset{\textup{(i)}}{\le}\ \Pp_y(\mathcal K\ge n)+\Pp_y\Bigl(\zeta_n>\frac{7n}{8\lambda}\Bigr)
  \ \overset{\textup{(ii)}}{\le}\ 2\,\Pp_y\Bigl(\zeta_n>\frac{7n}{8\lambda}\Bigr)+\Pp_y\Bigl(\mathcal V\ge\frac n8-\ell\Bigr)\notag\\
  &\ \overset{\textup{(iii)}}{\le}\ 2e^{-n}+e^{\alpha N\ell}e^{-\alpha Nn/8}
  \ \overset{\textup{(iv)}}{\le}\ 3\,e^{\alpha N\ell}\,e^{-\vartheta n} .\label{erg:eq:sigtail}
\end{align}

\firststep On $\{\mathcal K<n\}$ we have $\zeta_n=\sigma_E$.

\step On $\{\mathcal K\ge n\}$ $\zeta_1, \ldots, \zeta_n$ are click times, so
$\zeta_n=\tau_n$ and
$n\le K^\ast(\zeta_n)\overset{\eqref{d:eq:count}}{\le}\widehat\kappa(\zeta_n)\le\ell+\lambda\zeta_n+\mathcal V$,
because every click raises $K^\ast$ by at least $1$ and by the definition of
$\mathcal V$ in Lemma~\ref{lem:runmax}. If in addition
$\zeta_n\le\frac{7n}{8\lambda}$, then $\mathcal V\ge\frac n8-\ell$.

\step $\Pp_y\bigl(\zeta_n>\frac{7n}{8\lambda}\bigr)\le e^{-n}$ by
\eqref{erg:eq:zetatail}, which is proved in Step~3. Moreover
$\Pp_y\bigl(\mathcal V\ge\frac n8-\ell\bigr)\le e^{\alpha N\ell}e^{-\alpha Nn/8}$,
because \eqref{d:eq:runmax} gives
$\Pp_y(\mathcal V\ge a)\le e^{-2\alpha Na}\le e^{-\alpha Na}$ for $a>0$, and
for $a\le0$ the bound $e^{-\alpha Na}\ge1$ is trivial.

\step $\vartheta\le1$, $\vartheta\le\frac{\alpha N}8$ and
$e^{\alpha N\ell}\ge1$.

\pstep{Step 3: the tail of $\zeta_n$}
It holds \begin{equation}\label{erg:eq:zetatail}
  \Pp_y\Bigl(\zeta_n>\frac{7n}{8\lambda}\Bigr)
  \ {\le}\ e^{-7n/2}\,\E_y\bigl(e^{4\lambda\zeta_n}\bigr)
  \ {\le}\ \Bigl(\frac{e^{-3}}{2-\sqrt e}\Bigr)^n
  \ {\le}\ e^{-n} ,
\end{equation}

because $\E_y\bigl(e^{4\lambda\zeta_n}\bigr)\le\bigl(\frac{\sqrt e}{2-\sqrt e}\bigr)^n$,
which is proved in Step~4.

\pstep{Step 4: an exponential moment of $\zeta_n$}
For every $z\in\mathcal S$,
\begin{align*}
  \E_z\bigl(e^{4\lambda(\sigma_E\wedge\tau_1)}\bigr)
  & {=}\ 1+\int_0^\infty4\lambda e^{4\lambda s}\,\Pp_z(\sigma_E\wedge\tau_1>s)\,ds\\
  &\ \overset{\textup{(i)}}{\le}\ 1+\sum_{j\ge0}2^{-j}\int_{j/(8\lambda)}^{(j+1)/(8\lambda)}4\lambda e^{4\lambda s}\,ds\\
  &\ =\ 1+\bigl(\sqrt e-1\bigr)\sum_{j\ge0}\Bigl(\frac{\sqrt e}2\Bigr)^j
  \ =\ \frac{\sqrt e}{2-\sqrt e},
\end{align*}
where we used Theorem~\ref{mpv:tail} for the inequality.

\noindent Given $\mathcal F_{\zeta_k}$, the time $\zeta_{k+1}-\zeta_k$ has
on $\{\zeta_k<\sigma_E\}$ the law of $\sigma_E\wedge\tau_1$ under
$\Pp_{Y(\zeta_k)}$ by Lemma~\ref{lem:renewal}, and it is $0$ on
$\{\zeta_k=\sigma_E\}$. Hence
$\E_y\bigl(e^{4\lambda\zeta_{k+1}}\bigr)\le\frac{\sqrt e}{2-\sqrt e}\,\E_y\bigl(e^{4\lambda\zeta_k}\bigr)$
for every $k$, and therefore
$\E_y\bigl(e^{4\lambda\zeta_n}\bigr)\le\bigl(\frac{\sqrt e}{2-\sqrt e}\bigr)^n$.
\end{proof}

\begin{lemma}\label{erg:lem:return}
Let $R_2:=R_0+\lambda h+\frac{\ln2}{\alpha N}$,
$\widehat C:=\{z\in\mathcal S:z_0\ge2b,\ \kappa_1(z)\le R_2\}$ and
$\sigma_{\widehat C}:=\min\{n\ge0:Y(nh)\in\widehat C\}$. There is $\eta_2>0$ such that
\[
  \E_y\bigl(e^{\eta_2h\sigma_{\widehat C}}\bigr)\ \le\ \mathfrak c\,e^{\alpha N\kappa_1(y)}
  \qquad\forall y\in\mathcal S .
\]
\end{lemma}
\begin{proof}
For $\eta\in(0,\eta_1)$ let $\theta:=\frac\eta{\eta_1}\alpha N$ and
\[
  q(\eta):=e^{\eta h}\,6^{\eta/\eta_1}\,e^{\theta(R_0+\lambda h)}\Bigl(\frac34\Bigr)^{1/2}\Bigl(\frac{\eta_1}{\eta_1-\eta}\Bigr)^{1/2} .
\]
The function $q$ is continuous with $q(\eta)\to(\frac34)^{1/2}<1$ for
$\eta\to0$. We fix $\eta_2\in(0,\eta_1)$ with $q(\eta_2)<1$. Let
$y\in\mathcal S$, $\varrho_1:=\sigma_E$ and, for $j\ge1$,
\[
  T_j:=h\Bigl\lceil\frac{\varrho_j}h\Bigr\rceil,\qquad
  \varrho_{j+1}:=\inf\{t\ge T_j:Y(t)\in E\},\qquad
  J:=\min\{j\ge1:Y(T_j)\in\widehat C\} ,
\]
and $a_j:=\E_y\bigl(e^{\eta_2\varrho_j}\mathbf 1_{\{J\ge j\}}\bigr)$. All these
times are finite by \eqref{d:eq:sigbound} and Lemma~\ref{lem:renewal},
$Y(\varrho_j)\in E$ by Lemma~\ref{lem:stop}, and $T_j-\varrho_j\in[0,h)$ is
$\mathcal F_{\varrho_j}$-measurable.

\pstep{Step 1: the exponential moment}
We show
\begin{align*}
  \E_y\bigl(e^{\eta_2h\sigma_{\widehat C}}\bigr)
  &\ \overset{\textup{(i)}}{\le}\ e^{\eta_2h}\,\E_y\bigl(e^{\eta_2\varrho_J}\bigr)
  \ \overset{\textup{(ii)}}{\le}\ e^{\eta_2h}\sum_{j\ge1}a_j
  \ \overset{\textup{(iii)}}{\le}\ e^{\eta_2h}\,a_1\sum_{j\ge1}q(\eta_2)^{j-1}\\
  &\ \overset{\textup{(iv)}}{\le}\ \frac{6\,e^{\eta_2h}}{1-q(\eta_2)}\,e^{\alpha N\kappa_1(y)} .
\end{align*}

\firststep By \textup{(iii)},
$\Pp_y(J\ge j)\le a_j\le q(\eta_2)^{j-1}a_1\to0$, so $J<\infty$ almost surely. The
time $T_J$ is a multiple of $h$ with $Y(T_J)\in\widehat C$, so
$h\sigma_{\widehat C}\le T_J\le\varrho_J+h$.

\step $e^{\eta_2\varrho_J}=\sum_{j\ge1}e^{\eta_2\varrho_j}\mathbf 1_{\{J=j\}}
\le\sum_{j\ge1}e^{\eta_2\varrho_j}\mathbf 1_{\{J\ge j\}}$.

\step $a_{j+1}\le q(\eta_2)\,a_j$ for every $j\ge1$ by \eqref{erg:eq:attempt}, which
is proved in Step~2.

\step $a_1=\E_y\bigl(e^{\eta_2\sigma_E}\bigr)\le6\,e^{\alpha N\kappa_1(y)}$
by Lemma~\ref{erg:lem:sigE} and $\eta_2\le\eta_1$.

\pstep{Step 2: $a_{j+1}\le q(\eta_2)\,a_j$}
For $w\in E$, $r\in[0,h]$ and $\eta\in(0,\eta_1)$ let
$\sigma_E^r:=\inf\{t\ge0:Y(r+t)\in E\}$ and
$\Psi_\eta(w,r):=\E_w\bigl(\mathbf 1_{\{Y(r)\notin\widehat C\}}e^{\eta(r+\sigma_E^r)}\bigr)$.
We show
\begin{align}
  a_{j+1}
  &\ \overset{\textup{(i)}}{=}\ \E_y\Bigl(e^{\eta_2\varrho_j}\mathbf 1_{\{J\ge j\}}\,
     \E\bigl(\mathbf 1_{\{Y(T_j)\notin\widehat C\}}e^{\eta_2(\varrho_{j+1}-\varrho_j)}\bigm|\mathcal F_{\varrho_j}\bigr)\Bigr)\notag\\
  &\ \overset{\textup{(ii)}}{=}\ \E_y\Bigl(e^{\eta_2\varrho_j}\mathbf 1_{\{J\ge j\}}\,
     \Psi_{\eta_2}\bigl(Y(\varrho_j),T_j-\varrho_j\bigr)\Bigr)
  \ \overset{\textup{(iii)}}{\le}\ q(\eta_2)\,a_j .\label{erg:eq:attempt}
\end{align}

\firststep $\{J\ge j+1\}=\{J\ge j\}\cap\{Y(T_j)\notin\widehat C\}$, and
$\{J\ge j\}\in\mathcal F_{\varrho_j}$ because $T_i\le\varrho_j$ for $i<j$.

\step Lemma~\ref{lem:renewal} at $\varrho_j$. For the process
$(Y(\varrho_j+u))_{u\ge0}$ and $r=T_j-\varrho_j$, the state at time $r$ is
$Y(T_j)$ and $r+\sigma_E^r=\varrho_{j+1}-\varrho_j$. The map
$(w,r)\mapsto\Psi_\eta(w,r)$ is measurable. Indeed, the time
$\inf\{t\ge r:Y(t)\in E\}$ is non-decreasing and left-continuous in $r$,
because the left limit of $Y$ at a click time lies outside the closed set
$E'$ of Appendix~\ref{app:mpv}, and it is measurable for every $r$
(Lemma~\ref{lem:stop}). Hence it is jointly measurable in $r$ and the path.

\step $\Psi_{\eta_2}(w,r)\le q(\eta_2)$ for all $w\in E$ and $r\in[0,h]$
by \eqref{erg:eq:Psi}, which is proved in Step~3.

\pstep{Step 3: $\Psi_\eta\le q(\eta)$}
Let $w\in E$, $r\in[0,h]$ and $\eta\in(0,\eta_1)$. We show
\begin{align}
  \Psi_\eta(w,r)
  &\ \overset{\textup{(i)}}{=}\ \E_w\Bigl(\mathbf 1_{\{Y(r)\notin\widehat C\}}e^{\eta r}\,\E_{Y(r)}\bigl(e^{\eta\sigma_E}\bigr)\Bigr)
  \ \overset{\textup{(ii)}}{\le}\ e^{\eta h}6^{\eta/\eta_1}\,\E_w\Bigl(\mathbf 1_{\{Y(r)\notin\widehat C\}}e^{\theta\kappa_1(Y(r))}\Bigr)\notag\\
  &\ \overset{\textup{(iii)}}{\le}\ e^{\eta h}6^{\eta/\eta_1}e^{\theta(R_0+\lambda h)}\,\E_w\Bigl(\mathbf 1_{\{Y(r)\notin\widehat C\}}e^{\theta\mathcal V}\Bigr)\notag\\
  &\ \overset{\textup{(iv)}}{\le}\ e^{\eta h}6^{\eta/\eta_1}e^{\theta(R_0+\lambda h)}\,\Pp_w\bigl(Y(r)\notin\widehat C\bigr)^{1/2}\Bigl(\frac{\eta_1}{\eta_1-\eta}\Bigr)^{1/2}
  \ \overset{\textup{(v)}}{\le}\ q(\eta) .\label{erg:eq:Psi}
\end{align}

\firststep Lemma~\ref{lem:renewal} at the deterministic time $r$.

\step Jensen's inequality and Lemma~\ref{erg:lem:sigE} give
$\E_z(e^{\eta\sigma_E})\le\bigl(\E_z(e^{\eta_1\sigma_E})\bigr)^{\eta/\eta_1}\le6^{\eta/\eta_1}e^{\theta\kappa_1(z)}$.

\step
$\kappa_1(Y(r))\overset{\eqref{eq:hatcount}}{\le}\widehat\kappa(r)\le\kappa_1(w)+\lambda r+\mathcal V\overset{\eqref{eq:EinR0}}{\le}R_0+\lambda h+\mathcal V$
by the definition of $\mathcal V$ in Lemma~\ref{lem:runmax}.

\step The Cauchy--Schwarz inequality and
$\E_w\bigl(e^{2\theta\mathcal V}\bigr)=1+\int_0^\infty2\theta e^{2\theta a}\,\Pp_w(\mathcal V>a)\,da\le\frac{2\alpha N}{2\alpha N-2\theta}=\frac{\eta_1}{\eta_1-\eta}$
by \eqref{d:eq:runmax}.

\step $\Pp_w(Y(r)\notin\widehat C)\le\frac34$ by \eqref{erg:eq:EtoC}, which is
proved in Step~4.

\pstep{Step 4: from $E$ to $\widehat C$ within the time $h$}
Let $w\in E$, $r\in[0,h]$ and
$A:=\{X_0(s)\ge2b\text{ for all }s\le h\}$. We show
\begin{equation}\label{erg:eq:EtoC}
  \Pp_w\bigl(Y(r)\notin\widehat C\bigr)
  \ \overset{\textup{(i)}}{\le}\ \Pp_w(A^c)+\Pp_w\Bigl(\mathcal V>\frac{\ln2}{\alpha N}\Bigr)
  \ \overset{\textup{(ii)}}{\le}\ \frac12+\frac14 .
\end{equation}

\firststep On $A$ no click occurs up to time $r$, so $Y(r)=X(r)$ and
$Y_0(r)\ge2b$. If in addition $\mathcal V\le\frac{\ln2}{\alpha N}$, then
$\kappa_1(Y(r))\le R_0+\lambda h+\mathcal V\le R_2$ as in \textup{(iii)} of
Step~3, so $Y(r)\in\widehat C$.

\step Since $w_0\ge y_E\ge4b$ and $h\le\delta_b\le\delta_{2b}$,
Lemma~\ref{erg:lem:stay} with $2b$ in the place of $b$ gives
$\Pp_w(A)\ge\frac12$, and
$\Pp_w\bigl(\mathcal V>\frac{\ln2}{\alpha N}\bigr)\le e^{-2\ln2}=\frac14$ by
\eqref{d:eq:runmax}.
\end{proof}
\begin{proof}[Proof of Theorem~\ref{i:stat:c}]
Let $\widehat C$, $\sigma_{\widehat C}$ and $\eta_2$ be as in Lemma~\ref{erg:lem:return},
and
$V(y):=\E_y\bigl(e^{\eta_2h\sigma_{\widehat C}}\bigr)$. By
Lemma~\ref{erg:lem:return}, $1\le V(y)\le\mathfrak c\,e^{\alpha N\kappa_1(y)}$.

\pstep{Step 1: $P_hV\le e^{-\eta_2h}V+b_0\mathbf 1_{\widehat C}$ for a constant $b_0$}
Let $y\notin\widehat C$. Then $\sigma_{\widehat C}\ge1$, and by Lemma~\ref{lem:renewal} at the
time $h$, $V(y)=e^{\eta_2h}\,\E_y\bigl(V(Y(h))\bigr)=e^{\eta_2h}P_hV(y)$. Let
$y\in\widehat C$. Then
\[
  P_hV(y)\ \le\ \mathfrak c\,\E_y\bigl(e^{\alpha N\kappa_1(Y(h))}\bigr)
  \ \overset{\textup{(i)}}{\le}\ \mathfrak c\,e^{\alpha N(R_2+\lambda h)}\,\E_y\bigl(e^{\alpha N\mathcal V}\bigr)
  \ \overset{\textup{(ii)}}{\le}\ 2\,\mathfrak c\,e^{\alpha N(R_2+\lambda h)}\ =:\ b_0 .
\]

\firststep $\kappa_1(Y(h))\le\widehat\kappa(h)\le\kappa_1(y)+\lambda h+\mathcal V$
by \eqref{eq:hatcount} and Lemma~\ref{lem:runmax}, and $\kappa_1(y)\le R_2$.

\step
$\E_y\bigl(e^{\alpha N\mathcal V}\bigr)=1+\int_0^\infty\alpha Ne^{\alpha Na}\,\Pp_y(\mathcal V>a)\,da\le2$
by \eqref{d:eq:runmax}.

\pstep{Step 2: multiples of $h$}
The chain $(Y(nh))_{n\ge0}$ is irreducible and aperiodic with invariant
probability measure $\pi$ (Lemma~\ref{erg:lem:chain}\textup{(b)} and
Theorem~\ref{i:stat:a}). The set $\widehat C\subseteq F$ is petite by
Lemma~\ref{erg:lem:chain}\textup{(c)}. By Step~1,
Theorem~\ref{mt:thm:geo} applies with $\beta=1-e^{-\eta_2h}$ and gives
$r>1$ and $R<\infty$ with
$\|P_{nh}(y,\cdot)-\pi\|\le R\,V(y)\,r^{-n}$ for all $y\in\mathcal S$ and
$n\in\Nz$.

\pstep{Step 3: all times}
Let $t\ge0$ and $n:=\lfloor\frac th\rfloor$. Then
\[
  \bigl\|P_t(y,\cdot)-\pi\bigr\|
  \ {\le}\ \bigl\|P_{nh}(y,\cdot)-\pi\bigr\|
  \ \le\ R\,V(y)\,r^{-n}
  \ \le\ R\,r\,V(y)\,e^{-\rho t}
  \qquad\text{with }\rho:=\frac{\ln r}h .
\]
Here the first inequality holds because
$P_t(y,\cdot)-\pi=\bigl(P_{nh}(y,\cdot)-\pi\bigr)P_{t-nh}$ by
\eqref{erg:eq:markov} and Theorem~\ref{i:stat:a}, and applying a transition
kernel does not increase the total variation distance of two probability
measures. Moreover $V(y)\le\mathfrak c\,e^{\alpha N\kappa_1(y)}$.
\end{proof}

\appendix
\section{Known results and auxiliary proofs}\label{app:known}
\subsection{The system \texorpdfstring{\eqref{eq:DS}}{(1)}}
The three facts about \eqref{eq:DS} that the rest of the paper uses are stated
in Theorem~\ref{thm:S1M}. Part \textup{(a)} is quoted from \citet{PfaffelhuberStaabWakolbinger2012}, see also Theorem~3 of \citet{AudiffrenPardoux2013}.
Part \textup{(b)} is quoted from Section~2.3 of \citet{AudiffrenPardoux2013}.
Part \textup{(c)} is quoted from \citet{AudiffrenPardoux2013} (their
equations~(1.3)).
\begin{theorem}[Well-posedness and strong Markov property]\label{thm:S1M}
\begin{enumerate}[label=\textup{(\alph*)},ref=\thetheorem\textup{(\alph*)},leftmargin=*,itemsep=2pt]
\item\label{hyp:S1} Let $\xi>0$ and
$\mathbb S_\xi:=\bigl\{x\in\mathbb S:\ \sum_{k\ge0}x_k\,e^{\xi k}<\infty\bigr\}$.
For every $x\in\mathbb S_\xi$ the martingale problem for
\eqref{eq:DS} has exactly one solution $\Pp_x$, and its paths are continuous
functions from $[0,\infty)$ to $\mathbb S_\xi$. For every $x\in\mathbb S^\circ$,
$\Pp_x\bigl(X(t)\in\mathbb S^\circ\ \text{for all }t\ge0\bigr)=1$.
\item\label{wp:thm:markov} The family $(\Pp_x)_{x\in\mathbb S^\circ}$ is strong Markov.
\item\label{wp:sde} Let $x\in\mathbb S^\circ$. Under $\Pp_x$, for all
$t\ge0$,
\begin{align*}
  X_0(t)&\ =\ x_0+\int_0^t\bigl(\alpha\kappa_1(X(s))-\lambda\bigr)X_0(s)\,ds+M_0(t) ,\\
  \kappa_1(X(t))&\ =\ \kappa_1(x)+\int_0^t\bigl(\lambda-\alpha\kappa_2(X(s))\bigr)\,ds+M_1(t) ,
\end{align*}
where $M_0$ and $M_1$ are continuous local martingales with the quadratic
variations $\frac1N\int_0^tX_0(s)(1-X_0(s))\,ds$ and
$\frac1N\int_0^t\kappa_2(X(s))\,ds$.
\end{enumerate}
\end{theorem}
\begin{proof}
Only the last sentence of \textup{(a)} needs a proof. Let
$x\in\mathbb S^\circ$. For every $n\in\NN$ we have $x\in\mathbb S_n$, so the
paths of $\Pp_x$ are continuous functions to $\mathbb S_n$, where the
solutions for different $n$ coincide by uniqueness because
$\mathbb S_{n+1}\subseteq\mathbb S_n$. The claim follows since
$\mathbb S^\circ=\bigcap_{n\in\NN}\mathbb S_n$ is a countable intersection.
\end{proof}

\subsection{Proof of Theorem~\ref{thm:MPV}}\label{app:mpv}
\begin{proof}
\pstep{Step 1: adaptation of the setting of \citet{MarianiPardouxVelleret2025} to our case}
Let $\widetilde X(u):=X(Nu)$, with first click time
$\widetilde\tau_1=\tau_1/N$. It solves \eqref{eq:DS} with the parameters
$(\alpha N,\lambda N,1)$ in place of $(\alpha,\lambda,N)$, which is their
system~(1.1) for $d=\infty$. Their state space $\mathcal X_\infty$ is the set
of all $x\in\mathbb S$ with $x_0>0$ and $\sum_{k\ge0}k^6x_k<\infty$, with the
metric $d_6(x,x'):=|x_0-x_0'|+\sum_{k\ge1}k^6|x_k-x_k'|$. The Borel $\sigma$-fields of $\mathcal X_\infty$ and of
$\mathcal S$ are both generated by the coordinate maps $x\mapsto x_k$, so
$\mathcal S$ is a measurable subset of $\mathcal X_\infty$. Their main
theorems are stated for a selection
parameter in $(0,1)$, a restriction that comes from their model with
discrete state space. According to the first paragraph of the part
``Proofs'' of their paper, the line of proof holds for every
positive selection parameter and every positive mutation rate, and the
restriction to $(0,1)$ is needed only for the discrete state space. In
particular their Theorems~7.2.1 and~7.4.7, which concern the system
\eqref{eq:DS} only, hold for every positive selection parameter. This
matters here because the selection parameter $\alpha N$ of $\widetilde X$
can exceed $1$.

\pstep{Step 2: proof of \textup{(a)(i)}}
Theorem~7.2.1 of \citet{MarianiPardouxVelleret2025} with $t=\frac1{8\lambda N}$, $\eta=1$ and
$\epsilon=\frac12$ gives $m<\infty$ and $y_E>0$ such that their set~(7.2),
$E':=\{x\in\mathcal X_\infty:\ \sum_{k\ge0}k^3x_k\le m,\ x_j\ge y_E\text{ for all }j\le\lfloor m\rfloor+1\}$,
and the entrance time $\widetilde\tau_{E'}$ of
$\widetilde X$ into $E'$ satisfy
$\Pp_z\bigl(\widetilde\tau_{E'}\wedge\widetilde\tau_1>\frac1{8\lambda N}\bigr)\le\frac12$
for every $z\in\mathcal X_\infty$. These are the constants $m$ and $y_E$ of
Theorem~\ref{thm:MPV}. Since $\mathcal S\subseteq\mathcal X_\infty$ and $E$
and $E'$ are defined by the same two conditions, $E=E'\cap\mathcal S$. For
$z\in\mathcal S$ we have $Y(s)=X(s)\in\mathcal S$ for $s<\tau_1$, so
$\sigma_E\wedge\tau_1=N(\widetilde\tau_{E'}\wedge\widetilde\tau_1)$ and
therefore
$\Pp_z\bigl(\sigma_E\wedge\tau_1>\frac1{8\lambda}\bigr)\le\frac12$. For
every $n\ge0$, by Lemma~\ref{lem:renewal} at the time $\frac n{8\lambda}$,
\[
  \Pp_z\bigl(\sigma_E\wedge\tau_1>\tfrac{n+1}{8\lambda}\bigr)
  \ =\ \E_z\Bigl(\mathbf 1_{\{\sigma_E\wedge\tau_1>\tfrac n{8\lambda}\}}\,
      \Pp_{Y(n/(8\lambda))}\bigl(\sigma_E\wedge\tau_1>\tfrac1{8\lambda}\bigr)\Bigr)
  \ \le\ \tfrac12\,\Pp_z\bigl(\sigma_E\wedge\tau_1>\tfrac n{8\lambda}\bigr) ,
\]
and the claim follows by induction on $n$.

\pstep{Step 3: proof of \textup{(a)(ii)}}
By \textup{(a)(i)},
\[
  \E_z\bigl(\sigma_E\wedge\tau_1\bigr)
  \ =\ \int_0^\infty\Pp_z\bigl(\sigma_E\wedge\tau_1>u\bigr)\,du
  \ \le\ \frac1{8\lambda}\sum_{n\ge0}\Pp_z\bigl(\sigma_E\wedge\tau_1>\tfrac n{8\lambda}\bigr)
  \ \le\ \frac1{8\lambda}\sum_{n\ge0}2^{-n}
  \ =\ \frac1{4\lambda} .
\]

\pstep{Step 4: proof of \textup{(a)(iii)}}
This is Lemma~\ref{lem:stop} with $\varrho=0$, for which
$\varrho_E=\sigma_E$.
\pstep{Step 5: proof of \textup{(b)}}
Let $b>0$ and $\ell:=\lceil\frac1{2b}\rceil$, so that every $z\in\mathcal S$
with $z_0\ge b$ lies in their set
$\mathcal D_\ell=\{x\in\mathcal X_\infty:x_0\ge\frac1{2\ell}\}$. Their
Theorem~7.4.7 gives $L\in\NN$, $u_1>0$, $c_b>0$ and a probability measure
$\zeta'$ on $\mathcal X_\infty$ such that, with
$\widetilde T_L:=\inf\{u\ge0:\widetilde X_0(u)<\frac1{2L}\}$, the exit time
of $\widetilde X$ from $\mathcal D_L$,
\[
  \Pp_z\bigl(\widetilde X(u_1)\in B',\ u_1<\widetilde T_L\bigr)\ \ge\ c_b\,\zeta'(B')
  \qquad\text{for every }z\in\mathcal D_\ell\text{ and every Borel }B'\subseteq\mathcal X_\infty .
\]
Put $t_b:=Nu_1$. For $z\in\mathcal S\cap\mathcal D_\ell$, on
$\{u_1<\widetilde T_L\}$ we have $X_0(s)\ge\frac1{2L}>0$ for all $s\le t_b$,
so $\tau_1>t_b$, and $X(t_b)=\widetilde X(u_1)$. Hence
$\Pp_z\bigl(X(t_b)\in B',\ \tau_1>t_b\bigr)\ge c_b\,\zeta'(B')$. For
$B'=\mathcal X_\infty\setminus\mathcal S$ and the state $z$ in which no
individual has a mutation, which lies in $\mathcal S\cap\mathcal D_\ell$,
Theorem~\ref{hyp:S1} gives
$c_b\,\zeta'(B')\le\Pp_z\bigl(X(t_b)\notin\mathbb S^\circ\bigr)=0$. So
$\zeta'(\mathcal S)=1$, and \textup{(b)} holds with the restriction $\zeta_b$
of $\zeta'$ to $\mathcal S$.
\end{proof}

\begin{remark}[An alternative proof of Theorem~\ref{mpv:b} for initial states in $E$]\label{rem:lookdown}
For initial states $z\in E$, which is the case used in
Section~\ref{sec:minorisation}, Theorem~\ref{mpv:b} can also be proved
without Theorem~7.4.7 of \citet{MarianiPardouxVelleret2025}, for every
$t_b>0$ and with explicit constants. Such a proof is based on the density of
$\Pp_z$ with respect to the law of the neutral model
\citep[Proposition~4.8]{PfaffelhuberStaabWakolbinger2012} and on the
lookdown construction of \citet{DonnellyKurtz1996,DonnellyKurtz1999}.
\end{remark}

Lemma~\ref{lem:stop} is needed because the Markov property of
Lemma~\ref{lem:renewal} is applied at the times at which $Y$ enters $E$,
and it requires these times to be stopping times of the filtration
generated by $X$. The process $Y$ jumps at the clicks, so the standard result for continuous
processes and closed sets does not apply to $Y$ directly.

\begin{lemma}[Stopping times]\label{lem:stop}
 For every stopping time $\varrho$, the time
  $\varrho_E:=\inf\{t\ge\varrho:Y(t)\in E\}$ is a stopping time, and
  $Y(\varrho_E)\in E$ on $\{\varrho_E<\infty\}$.
\end{lemma}
\begin{proof}
We use the notation of the proof of Theorem~\ref{thm:MPV}. For $n\ge0$ and
$t\ge\tau_n$ let $Z_n(t):=\bigl(X_{K^\ast(\tau_n)+k}(t)\bigr)_{k\ge0}$. This
process is adapted and continuous for the metric $d_6$, and $Z_n(t)=Y(t)$ for
$\tau_n\le t<\tau_{n+1}$. For $t\ge\tau_{n+1}$ the class $0$ of $Z_n(t)$ is
empty by Lemma~\ref{lem:clicks}, so $Z_n(t)\notin E'$. Hence
\[
  \varrho_E\ =\ \min_{n\ge0}D_n,\qquad
  D_n:=\inf\{t\ge\varrho\vee\tau_n:\ Z_n(t)\in E'\} .
\]
Let $g_n(t)$ be the distance of $Z_n(t)$ from the closed set $E'$ for $d_6$.
Since $g_n$ is continuous,
\[
  \{D_n\le t\}\ =\ \{\varrho\vee\tau_n\le t\}\cap\bigcap_{j\ge1}\
  \bigcup_{q\in(\mathbb Q\cap[0,t])\cup\{t\}}\{\varrho\vee\tau_n\le q,\ g_n(q)<\tfrac1j\}
  \ \in\ \mathcal F_t ,
\]
so $D_n$ is a stopping time, and $Z_n(D_n)\in E'$ on $\{D_n<\infty\}$. Since
$D_n\ge\tau_n\to\infty$, the minimum over $n$ is attained, and
$\{\varrho_E\le t\}=\bigcup_n\{D_n\le t\}\in\mathcal F_t$. If
$\varrho_E=D_n<\infty$, then $D_n<\tau_{n+1}$ and
$Y(\varrho_E)=Z_n(D_n)\in E$.

$\zeta_{k+1}$ is the minimum of $\sigma_E$ and the first
click time after the stopping time $\zeta_k$, and
$T_j=h\lceil\varrho_j/h\rceil$ is a stopping time because it is at least
$\varrho_j$ and $\mathcal F_{\varrho_j}$-measurable.
\end{proof}

\subsection{Markov chains}
This subsection states, in the notation of this paper, the results of
\citet{MeynTweedie2009} that are used, and combines them into the form in
which they are applied (Theorem~\ref{d:thm:MT}). Throughout this subsection
$(\mathsf M_n)_{n\ge0}$ is a Markov chain on a countably generated measurable space
$(\mathsf X,\mathcal X)$ with transition kernel $P$, and $\Pp_y$ is its law
when $\mathsf M_0=y$. For $C\in\mathcal X$ let
$n_C:=\min\{n\ge1:\ \mathsf M_n\in C\}$
be the first return time to $C$. We use the notions of Definition~\ref{mt:def}.
\begin{definition}\label{mt:def}
\begin{enumerate}[leftmargin=*,itemsep=1pt]
\item[\textup{(a)}] The chain is $\varphi$-irreducible, for a non-trivial
  measure $\varphi$ on $\mathsf X$, if $\Pp_y(n_A<\infty)>0$ for every
  $y\in\mathsf X$ and every $A$ with $\varphi(A)>0$.
\item[\textup{(b)}] A set $C\in\mathcal X$ is petite if there are a
  probability distribution $a$ on $\Nz$ and a non-trivial measure $\varphi$
  on $\mathsf X$ with $\sum_{k\ge0}a(k)P^k(y,\cdot)\ge\varphi(\cdot)$ for all
  $y\in C$. A bound
  $\sum_{k=1}^{n}P^k(y,\cdot)\ge\epsilon\,\varphi'(\cdot)$ for all $y\in C$,
  with $n\in\NN$, $\epsilon>0$ and a probability measure $\varphi'$, is the
  case in which $a$ is the uniform distribution on $\{1,\dots,n\}$ and
  $\varphi=\frac\epsilon n\varphi'$.
\item[\textup{(c)}] A measure $\pi$ on $\mathsf X$ is invariant if it is
  $\sigma$-finite and $\pi P=\pi$.
\item[\textup{(d)}] Let the chain be irreducible with maximal irreducibility
  measure $\psi$. It is Harris recurrent if
  $\Pp_y(\mathsf M_n\in A\text{ for infinitely many }n)=1$ for every $y\in\mathsf X$
  and every $A$ with $\psi(A)>0$. It is positive if
  it has an invariant probability measure, and positive Harris recurrent if
  it is both.
\item[\textup{(e)}] Let the chain be irreducible with maximal irreducibility
  measure $\psi$. A $d$-cycle is a collection of disjoint sets
  $D_1,\dots,D_d\in\mathcal X$ with $P(y,D_{i+1})=1$ for every $y\in D_i$ and
  $i=1,\dots,d$, where $D_{d+1}:=D_1$, and with
  $\psi\bigl(\mathsf X\setminus\bigcup_iD_i\bigr)=0$. The chain is aperiodic
  if every $d$-cycle has $d=1$.
\end{enumerate}
\end{definition}
\noindent
Some results of \citet{MeynTweedie2009} are used in this paper (Theorem~\ref{mt:thm}).
\begin{theorem}[\citet{MeynTweedie2009}]\label{mt:thm}
\leavevmode 
\begin{enumerate}[label=\textup{(\alph*)},ref=\thetheorem\textup{(\alph*)},leftmargin=*,itemsep=2pt]
\item\label{mt:prop:psi} \emph{Maximal irreducibility measure \textup{(Prop.~4.2.2)}.} If the chain is
  $\varphi$-irreducible, then there is a probability measure $\psi$ on
  $\mathsf X$ such that the chain is $\psi$-irreducible and $\psi$ is equivalent to
  $\sum_{n\ge0}2^{-(n+1)}\varphi'P^n$ for every finite measure $\varphi'$ for
  which the chain is $\varphi'$-irreducible.
\item\label{mt:prop:harris} \emph{Harris recurrence \textup{(Prop.~9.1.7(ii))}.} If the chain is
  irreducible and $C$ is a petite set with $\Pp_y(n_C<\infty)=1$ for every
  $y\in\mathsf X$, then the chain is Harris recurrent.
\item\label{mt:thm:inv} \emph{Invariant measure \textup{(Thms.~10.4.4 and~10.4.9, Prop.~10.1.2(iii))}.} If the
  chain is Harris recurrent, then it has an invariant measure $\pi$, which is
  unique up to constant multiples and equivalent to $\psi$, and
  $\pi(C)<\infty$ for every petite set $C$.
\item\label{mt:prop:pos} \emph{Positivity \textup{(Prop.~14.1.1)}.} Let the chain be Harris recurrent with
  invariant measure $\pi$, let $f:\mathsf X\to[1,\infty)$ be measurable, and
  let $C\in\mathcal X$ satisfy $\pi(C)<\infty$ and
  $\sup_{y\in C}\E_y\bigl(\sum_{n=0}^{n_C-1}f(\mathsf M_n)\bigr)<\infty$. Then
  $\pi(\mathsf X)<\infty$ and $\int f\,d\pi<\infty$.
\item\label{mt:thm:lln}  \textup{(Thm.~17.0.1(i), Prop.~17.1.6)}. Let the chain
  be positive Harris recurrent with invariant probability measure
  $\widetilde\nu$, and let $g:\mathsf X\to\RR$ be measurable with
  $\int|g|\,d\widetilde\nu<\infty$. Then, for every initial distribution,
  $\frac1n\sum_{k=1}^{n}g(\mathsf M_k)\conv{n\to\infty}{\text{a.s.}}\int g\,d\widetilde\nu$.
\item\label{mt:thm:pos} \textup{(Prop.~10.1.1, Thm.~10.4.9)}.
  If the chain is irreducible and has an invariant probability measure
  $\pi$, then $\pi$ is equivalent to $\psi$.
\item\label{mt:thm:geo} \emph{Geometric ergodicity \textup{(Theorem~15.0.2)}.}
  Let the chain be irreducible and aperiodic with invariant probability
  measure $\pi$. Assume that there are a petite set $C$, constants
  $\beta>0$ and $b_0<\infty$ and a measurable $V:\mathsf X\to[1,\infty)$ with
  $PV\le(1-\beta)V+b_0\mathbf 1_C$, where $PV(y):=\int P(y,dz)V(z)$. Then
  there are $r>1$ and $R<\infty$ such that
  $\sup_{A\in\mathcal X}|P^n(y,A)-\pi(A)|\le R\,V(y)\,r^{-n}$ for every
  $y\in\mathsf X$ and $n\in\Nz$.
\end{enumerate}
\end{theorem}
Theorem~\ref{d:thm:MT} combines these results. 
\begin{theorem}[Positive Harris recurrence from a petite set]\label{d:thm:MT}
Let $f:\mathsf X\to[1,\infty)$ be measurable and let $C$ be a petite set. Assume
\begin{enumerate}[leftmargin=*,itemsep=0pt]
\item[\textup{(H1)}] $\Pp_y(n_C<\infty)=1$ for every $y\in\mathsf X$,
\item[\textup{(H2)}] $\displaystyle\sup_{y\in C}\ \E_y\Bigl(\sum_{n=0}^{n_C-1}f(\mathsf M_n)\Bigr)<\infty$.
\end{enumerate}
Then the chain is positive Harris recurrent, and its invariant probability
measure $\widetilde\nu$ is unique and satisfies $\int f\,d\widetilde\nu<\infty$.
\end{theorem}
\begin{proof}
\pstep{Step 1: the chain is $\varphi$-irreducible}
Let $a$ and $\varphi$ be as in
Definition~\ref{mt:def}\textup{(b)}, let $\varphi(B)>0$ and $y\in\mathsf X$.
By \textup{(H1)} there is $n\ge1$ with $\Pp_y(\mathsf M_n\in C)>0$, and
\[
  \sum_{k\ge0}a(k)P^{n+k}(y,B)
  \;\ge\;\E_y\Bigl(\mathbf 1_{\{\mathsf M_n\in C\}}\sum_{k\ge0}a(k)P^k(\mathsf M_n,B)\Bigr)
  \;\ge\;\varphi(B)\,\Pp_y(\mathsf M_n\in C)\;>\;0 .
\]
Hence $P^{n+k}(y,B)>0$ for some $k$, so the chain is $\varphi$-irreducible.
\pstep{Step 2: the chain is positive Harris recurrent}
By Step 1, Theorem~\ref{mt:prop:harris} and
\textup{(H1)} the chain is Harris recurrent. By Theorem~\ref{mt:thm:inv} it
has an invariant measure $\pi$, unique up to constant multiples, with
$\pi(C)<\infty$. By Theorem~\ref{mt:prop:pos} and \textup{(H2)},
$\pi(\mathsf X)<\infty$ and $\int f\,d\pi<\infty$. Hence
$\widetilde\nu:=\pi/\pi(\mathsf X)$ is the unique invariant probability
measure, and $\int f\,d\widetilde\nu<\infty$.
\end{proof}

\section*{Statement on AI use}
The author used Claude to write the TikZ code that produces the figures, to
suggest and draft parts of the proofs, to suggest some of the claims, to proofread the manuscript and to
improve the wording. All statements and proofs were checked by the author,
who takes full responsibility for the content.

\begin{acks}
The author thanks Peter Pfaffelhuber for introducing her to this model and
for his continuous and strong support. The author declares that there are no
conflicts of interest.
\end{acks}


\begin{thebibliography}{99}

\bibitem[Audiffren and Pardoux(2013)]{AudiffrenPardoux2013} Audiffren, J. and
  Pardoux, E.: Muller's ratchet clicks in finite time. \emph{Stochastic
  Process. Appl.} \textbf{123}, (2013), 2370--2397.

\bibitem[Donnelly and Kurtz(1996)]{DonnellyKurtz1996} Donnelly, P. and
  Kurtz, T. G.: A countable representation of the Fleming--Viot
  measure-valued diffusion. \emph{Ann. Probab.} \textbf{24}, (1996),
  698--742.

\bibitem[Donnelly and Kurtz(1999)]{DonnellyKurtz1999} Donnelly, P. and
  Kurtz, T. G.: Particle representations for measure-valued population
  models. \emph{Ann. Probab.} \textbf{27}, (1999), 166--205.

\bibitem[Etheridge et~al.(2007)Etheridge, Pfaffelhuber, and Wakolbinger]{EtheridgePfaffelhuberWakolbinger2009}
  Etheridge, A., Pfaffelhuber, P. and Wakolbinger, A.: How often does the
  ratchet click? Facts, heuristics, asymptotics, \ARXIV{0709.2775}

\bibitem[Haigh(1978)]{Haigh1978} Haigh, J.: The accumulation of deleterious
  genes in a population -- Muller's ratchet. \emph{Theoret. Population Biol.}
  \textbf{14}, (1978), 251--267.

\bibitem[Heinzel et~al.(2026)Heinzel, Pfaffelhuber, and Wakolbinger]{heinzel2026small}
  Heinzel, C. S., Pfaffelhuber, P. and Wakolbinger, A.: A small noise
  approximation for Muller's ratchet, \ARXIV{2606.15842}

\bibitem[Mariani et~al.(2025)Mariani, Pardoux, and Velleret]{MarianiPardouxVelleret2025}
  Mariani, M., Pardoux, E. and Velleret, A.: Metastability between the clicks
  of Muller's ratchet. \emph{Probab. Theory Related Fields} \textbf{192},
  (2025), 721--802.

\bibitem[Meyn and Tweedie(2009)]{MeynTweedie2009} Meyn, S. and Tweedie,
  R. L.: Markov chains and stochastic stability. Second edition.
  \emph{Cambridge University Press}, Cambridge, 2009.

\bibitem[Muller(1964)]{Muller1964} Muller, H. J.: The relation of
  recombination to mutational advance. \emph{Mutat. Res.} \textbf{1}, (1964),
  2--9.

\bibitem[Pfaffelhuber et~al.(2012)Pfaffelhuber, Staab, and Wakolbinger]{PfaffelhuberStaabWakolbinger2012}
  Pfaffelhuber, P., Staab, P. R. and Wakolbinger, A.: Muller's ratchet with
  compensatory mutations. \emph{Ann. Appl. Probab.} \textbf{22}, (2012),
  2108--2132.

\end{thebibliography}
\end{document}